\documentclass[12pt]{article}
\usepackage[top=0.92in,bottom=0.92in,left=1in,right=1in]{geometry}
\usepackage[T1]{fontenc}
\usepackage{lmodern,microtype}
\usepackage{amsmath,amsthm,amssymb,mathtools}
\usepackage{enumitem,array}
\usepackage{needspace}
\setlist[enumerate]{topsep=3pt,itemsep=2pt,parsep=0pt,partopsep=0pt}
\usepackage{hyperref}
\hypersetup{colorlinks=true,linkcolor=blue,citecolor=blue,urlcolor=blue,
 pdftitle={Even and Eventual Universality of Diagonal Quadratic Forms over Integral Matrix Rings},
 pdfauthor={Hongjian Li and Weilin Zhang}}
\allowdisplaybreaks
\numberwithin{equation}{section}
\newtheorem{theorem}{Theorem}[section]
\newtheorem{lemma}[theorem]{Lemma}
\newtheorem{proposition}[theorem]{Proposition}
\newcommand{\F}{\mathbb F}
\newcommand{\Z}{\mathbb Z}
\newcommand{\Q}{\mathbb Q}
\newcommand{\tr}{\operatorname{tr}}
\newcommand{\rank}{\operatorname{rank}}
\newcommand{\SL}{\operatorname{SL}}
\newcommand{\diag}{\operatorname{diag}}
\newcommand{\im}{\operatorname{im}}

\newcommand{\Cent}{\operatorname{Cent}}
\newcommand{\ad}{\operatorname{ad}}
\newcommand{\ba}{\boldsymbol a}

\AtBeginDocument{%
  \setlength{\topsep}{5pt plus 2pt minus 2pt}%
  \setlength{\abovedisplayskip}{5.5pt plus 2pt minus 2pt}%
  \setlength{\belowdisplayskip}{5.5pt plus 2pt minus 2pt}%
  \setlength{\abovedisplayshortskip}{2pt plus 2pt}%
  \setlength{\belowdisplayshortskip}{4pt plus 2pt minus 1pt}}
\begin{document}
\title{Even and Eventual Universality of Diagonal Quadratic Forms over Integral Matrix Rings}
\author{
Hongjian Li$^{1,}$\footnote{E-mail: lhj@gdufs.edu.cn. Supported by the Youth Fund Project for Humanities and Social Sciences Research of the Ministry of Education of China, entitled "Research on the Decidability of Matrix Diophantine Equations to Expand the Pool of Candidate Hard Problems for Post-Quantum Cryptography" (Grant No. 26YJCAQ005), and by the Projects of Guangdong University of Foreign Studies (Grant Nos. 2026XJJG050 and 2024RC063).}\quad
Weilin Zhang$^{2,}$\footnote{Corresponding author. E-mail: weilin@gzhu.edu.cn.}\\
{\small\it $^{1}$School of Mathematics and Statistics, Guangdong University of Foreign Studies,}\\
{\small\it Guangzhou 510006, Guangdong, P. R. China}\\
{\small\it $^{2}$School of Mathematics and Information Science, Guangzhou University,}\\
{\small\it Guangzhou 510006, Guangdong, P. R. China}
}
\date{}
\maketitle

\noindent\textbf{Abstract.}\quad
We characterize the integral diagonal quadratic forms that represent
every integral matrix of some order $n\ge2$. At least three coefficients
must be nonzero modulo four, and the remaining coefficients after any
one deletion must have greatest common divisor one. These conditions
suffice for universality in every even order and in all sufficiently
large orders.



\section{Introduction}

Let $\ba=(a_1,\ldots,a_\ell)\in\Z^\ell$ and
$Q_{\ba}(X_1,\ldots,X_\ell)=\sum_{i=1}^\ell a_iX_i^2$.
We call $Q_{\ba}$ \emph{universal in order $n$} if it represents
every $A\in M_n(\Z)$ with $X_i\in M_n(\Z)$. The $X_i$ need not commute.

Vaserstein~\cite{Vaserstein1986} proved that three squares suffice
in every order $n\ge2$. For pairwise coprime coefficients, Koo and
Lee~\cite{KooLee2025} proved that five variables suffice in order
three and six in every order $n\ge4$. Our theorem relates Lee's criterion for order
two~\cite{Lee2018} to universality in higher orders.
Put $d_i=\gcd(a_j:j\ne i)$, with $\gcd(0,\ldots,0)=0$.

\Needspace{6\baselineskip}
\begin{theorem}\label{thm:main}
Let $\ba\in\Z^\ell$ with $\ell\ge3$. The following statements are equivalent.
\begin{enumerate}[label=\textup{(\roman*)},ref=(\roman*),leftmargin=2.6em,nosep,topsep=3pt]
\item\label{it:some} $Q_{\ba}$ is universal in some order $n\ge2$.
\item\label{it:even} $Q_{\ba}$ is universal in every even order $n\ge2$.
\item\label{it:large} There exists $N=N(\ba)\ge2$ such that $Q_{\ba}$ is universal in every order $n\ge N$.
\item\label{base} $d_i=1$ for every $i$, and $4\nmid a_i$ for at least three indices $i$.
\end{enumerate}
\end{theorem}

The gcd condition is equivalent to having at least two units modulo
each prime $p$, since $p\mid d_i$ exactly when $p\mid a_j$ for all $j\ne i$.
For three variables condition~\ref{base} therefore reads
\begin{equation}\label{gn:C0}
 \gcd(a,b)=\gcd(b,c)=\gcd(c,a)=1,\qquad 4\nmid abc.
\end{equation}
Section~\ref{sec:reduction} proves necessity and reduces sufficiency
to \eqref{gn:C0} by a single integral substitution. In even order
we solve two linear equations in square blocks (Section~\ref{sec:even}).
In odd order the unequal block sizes introduce a trace condition.
Solving it over $\Z$ leaves binary equations modulo the odd prime
powers dividing $abc$ (Section~\ref{sec:odd}). We treat nonzero
reductions in Section~\ref{sec:nonzero} and zero reductions in
Section~\ref{sec:zeros}. Only the last step uses a bound beyond $n\ge5$.

\medskip
\noindent\textit{Notation.}
Write $M_{r,s}(R)$ for $r\times s$ matrices, $I_d$ or $I$ for
the identity, $e_i$ for a coordinate vector, $E_{ij}$ for a matrix
unit and $J_d=\sum_{i<d}E_{i+1,i}$ for the lower shift.
We use $X_{12}$ for a block and $X_{i,j}$ for an entry.
Put $\{X,Y\}=XY+YX$, $\ad_X(Y)=[X,Y]=XY-YX$ and
$\Cent(X)=\ker\ad_X$. The trace pairing is $\tr(BC)$.
Write $\chi_A$ for the characteristic polynomial of $A$. For
monic $f$, $C_f$ represents multiplication by $T$ on $R[T]/(f)$
in the basis $1,T,\ldots,T^{\deg f-1}$. A basis $P$ gives $P^{-1}AP$.
We write $\Z_{(p)}$ for the localization at $p$. Bars denote
reduction, except that $\bar k$ is an algebraic closure of $k$.
The entries of a primitive row or column generate the unit ideal.
We call the input matrices \emph{sources} and, for a binary
form, its value the \emph{norm} of the pair.

\Needspace{10\baselineskip}
\section{Congruence obstructions and ternary reduction}\label{sec:reduction}
\begin{proposition}\label{gn:uniform}
If $Q_{\ba}$ is universal in some order $n\ge2$, then
condition~\textup{\ref{base}} of Theorem~\ref{thm:main} holds.
\end{proposition}
\begin{proof}
If at most one coefficient is a unit modulo a prime $p$, a
representation of $J_n$ is either impossible modulo $p$ or gives
$X^2=uJ_n$ with $u\in\F_p^\times$. In the latter case $X$ is
nilpotent, so $X^n=0$. As $2(n-1)\ge n$, this contradicts
$X^{2(n-1)}=u^{n-1}J_n^{n-1}\ne0$.

Suppose fewer than three coefficients survive modulo four.
By the case $p=2$ exactly two survive, both odd. Call them
$a,b$ and put $\eta=(a+b)/2$. For $A\equiv\eta I\pmod2$, write
$A\equiv aX^2+bY^2\pmod4$. Then $Z=\eta I-Y$ satisfies
$\bar X^2=\bar Z^2$ since $\eta^2\equiv\eta\pmod2$. Over $\F_2$ we have
$\chi_{T^2}(s^2)=\det((sI-T)^2)=\chi_T(s)^2=\chi_T(s^2)$,
so $\chi_X\equiv\chi_Z\pmod2$.

For an integral matrix $T$, the coefficient $c_2(T)$ of $s^{n-2}$
in $\chi_T(s)$ is the sum of the principal minors of order two.
Thus $\tr(T^2)=(\tr T)^2-2c_2(T)$, giving
$\tr(X^2)\equiv\tr(Z^2)\pmod4$ since squares modulo four depend
only on parity. Using $a+b=2\eta$ and $\tr(Y^2)\equiv\tr Y\pmod2$,
we obtain
\[
 \tr A\equiv an\eta^2+2\eta\bigl(\tr(Y^2)-a\tr Y\bigr)
 \equiv an\eta^2\pmod4.
\]
Universality would force this congruence for both $\eta I$ and
$\eta I+2E_{11}$, whose traces differ by two.
\end{proof}

\begin{proposition}\label{cor:reduction}
Under condition~\textup{\ref{base}} of Theorem~\ref{thm:main} there are nonzero integers $a,b,c$ satisfying
\eqref{gn:C0}, with $a,b$ odd, such that an integral linear
substitution transforms $Q_{\ba}$ into $aU^2+bV^2+cW^2$ in every
order.
\end{proposition}
\begin{proof}
Omit zero coefficients, which preserves~\ref{base}. Reorder the
remaining $r\ge3$ so that $a_1,a_2$ are odd and $4\nmid a_3$.
For $r=3$ we already have \eqref{gn:C0}. For $r\ge4$ put
$B(x,y)=\sum_i a_ix_iy_i$, $q(x)=B(x,x)$ and $D=|a_1\cdots a_r|$.
For mutually orthogonal $v_1,v_2,v_3\in\Z^r$ we have
\begin{equation}\label{eq:ternary-substitution}
 \sum_i a_i\Bigl(\sum_{j=1}^3(v_j)_iU_j\Bigr)^2
 =\sum_{j=1}^3 q(v_j)U_j^2.
\end{equation}
Indeed the mixed terms are $B(v_j,v_l)\{U_j,U_l\}$ for $j<l$.

We choose $v_j\equiv e_j\pmod2$ successively, with
$A_j=q(v_j)$, imposing
\[
 \gcd(A_1,D)=\gcd(A_2,DA_1)=\gcd(A_3,A_1A_2)=1.
\]
Suppose $k$ vectors have been chosen, $0\le k\le2$, and let
$L=\{x\in\Z^r:B(x,v_j)=0,\ 1\le j\le k\}$.
The chosen norms are odd and nonzero, so $\rank L=r-k$.
Since $\Z^r/L$ embeds in $\Z^k$, it is free. Thus $L$ is a direct
summand and its image modulo every prime has dimension $r-k$.
Modulo two this image is therefore the entire solution space
$x_1=\cdots=x_k=0$, containing $e_{k+1}$. Consider an odd prime $p$
dividing the second argument of the next gcd.

If $p\mid D$, then $k\le1$ and the previous norms are units.
Their lines split off orthogonally, leaving exactly the image
of $L$ by dimension. Its rank as a quadratic space is at least
$2-k$ since at least two coefficients are units at $p$.

If $p\nmid D$, then $p$ divides exactly one previous norm.
The other $k-1$ vectors span a nonsingular subspace modulo $p$.
Its orthogonal complement is nonsingular of dimension $r-k+1$
and contains the image of $L$ as a hyperplane. This hyperplane has
radical of dimension at most one, hence rank at least $r-k-1\ge1$.

In either case positive rank gives a nonzero value by polarization.
The Chinese remainder theorem on $L$ realizes all these choices
together with $e_{k+1}$ modulo two. The norm is congruent to
$a_{k+1}$ modulo four, hence nonzero.
Now take $(a,b,c)=(A_1,A_2,A_3)$ in \eqref{eq:ternary-substitution}.
\end{proof}

\begin{lemma}\label{sl}
An integral linear map that is surjective modulo every prime
is surjective over $\Z$. If its image contains $D\Z^t$ in a target $\Z^t$
with $D\ne0$, membership can be tested over $\Z_{(p)}$ for
$p\mid D$. Also, for $n\ge2$ special linear matrices modulo
pairwise coprime moduli lift simultaneously to $\SL_n(\Z)$.
\end{lemma}
\begin{proof}
Smith normal form gives the first two assertions. For the last,
work modulo each prime power. Every unimodular column contains
a unit, so row additions, signed swaps and paired scalings suffice
by elimination. For $T_{ij}(x)=I+xE_{ij}$,
$T_{12}(u)T_{21}(-u^{-1})T_{12}(u)=W(u)=
\left(\begin{smallmatrix}0&u\\-u^{-1}&0\end{smallmatrix}\right)$
and $W(u)W(-1)=\diag(u,u^{-1})$. Lift each elementary parameter
to an integer zero at the other prime powers, then multiply.
\end{proof}

\section{Universality in even order}\label{sec:even}
Assume \eqref{gn:C0} with $a,b$ odd and let $n=2q\ge4$.
After matching the left block column we solve two linear equations.
The odd primes admit a common treatment. At two we separate
the cases in Sections~\ref{sec:first-even} and~\ref{sec:second-even}.

\subsection{Two linear equations in square blocks}
Choose $ar+bs=1$ with $c\mid r$, possible since $\gcd(ac,b)=1$.
Write
\[
 m=ab,\quad h=a+b,\quad d=s-r,\quad e=ar^2+bs^2,\quad N=m+4ce.
\]
Here $m,d,e,N$ are odd. Since $he-md^2=1$ and
$be\equiv(bs)^2\equiv1\pmod{|c|}$, we have $\gcd(e,mc)=1$
and $\gcd(N,2mce)=1$.

Write the target in a basis to be chosen as
$A=\left(\begin{smallmatrix}P&E_A\\ F&S\end{smallmatrix}\right)$,
$\Delta=P-S$. Choose $J,\Lambda\in M_q(\Z)$ with
$J\equiv2c\Lambda\pmod{|N|}$ and put
\begin{equation}\label{eq:K}
 K=\frac{J-2c\Lambda}{N},\quad T_0=\Lambda+2eK,\quad
 D_0=meK^2+cT_0^2=\frac{eJ^2+mc\Lambda^2}{N}.
\end{equation}
Indeed $J=mK+2cT_0$, and the mixed products cancel in $eJ^2+mc\Lambda^2$.

\begin{lemma}\label{matrix-scalar-recovery}
Suppose $M,L_0$ solve
\begin{equation}\label{matrix-scalar-first}
 \{J,M\}+\{F,L_0\}=\Delta+D_0
\end{equation}
over $\Z$. Set
\[
\begin{aligned}
 L&=L_0+dJ+(h/2+2cd^2)F-4cdM,\\
 R&=rL+bM,\qquad T=sL-aM,\qquad W=P-aR^2-bT^2-4cM^2 .
\end{aligned}
\]
Define $\mathcal T(B)=[M,B]+B(dF+eK)$ and
$\Phi(G,E)=\mathcal T(mG+2cE)+cE\Lambda$.
Then $A$ is represented by $Q_{a,b,c}$ if
\begin{equation}\label{eq:second}
 \mathcal E=E_A-[L,W]-W(hF+mdK)\ \in\ \im\Phi .
\end{equation}
The image contains $mc\det(\Lambda)M_q(\Z)$ and all values
\begin{equation}\label{eq:fixed-tail-image}
 \Phi(U,2eU)=N([M,U]+dUF)+eUJ .
\end{equation}
\end{lemma}
\begin{proof}
Take $\Phi(G,E)=\mathcal E$. With $F_1=F+bsK$, $F_2=F-arK$
and $D=2dF+T_0$, put
\[
 X=\begin{pmatrix}R&W+bsG\\rI&F_1-R\end{pmatrix},\quad
 Y=\begin{pmatrix}T&W-arG\\sI&F_2-T\end{pmatrix},\quad
 Z=\begin{pmatrix}2M&E\\0&D-2M\end{pmatrix}.
\]
The left blocks of $aX^2+bY^2+cZ^2$ are $P,F$ since
$ar(W+bsG)+bs(W-arG)=W$ and $arF_1+bsF_2=F$.
The diagonal difference of $X^2$ is $\{R,F_1\}-F_1^2$, and
similarly for $Y^2$. Using $aR+bT=L$ and $sR-rT=M$ gives
\[
\begin{aligned}
 a\{R,F_1\}+b\{T,F_2\}&=\{L,F\}+m\{M,K\},\\
 aF_1^2+bF_2^2&=hF^2+md\{F,K\}+meK^2 .
\end{aligned}
\]
Subtract the second line from the first and add $c(\{2M,D\}-D^2)$.
Since $mK+2cT_0=J$, the result is
$\{J,M\}+\{F,L_0\}-D_0=\Delta$. The upper-right block is
\[
 [L,W]+W(aF_1+bF_2)+m([M,G]+G(sF_1-rF_2))+c(2[M,E]+ED).
\]
This is $E_A$ by \eqref{eq:second}, since $aF_1+bF_2=hF+mdK$,
$sF_1-rF_2=dF+eK$ and $D=2(dF+eK)+\Lambda$.
Finally $\Phi(-2cB,mB)=mcB\Lambda$ gives the inclusion by the
adjugate identity, and \eqref{eq:fixed-tail-image} follows from
$NK+2c\Lambda=J$.
\end{proof}

\subsection{Choice of basis and the odd primes}
\begin{lemma}\label{general-even-corner}
Let $A$ act on $V=k^{2d}$ over a field $k$. Put
$r=\min\{d,\min_{\lambda\in k}\rank(A-\lambda I)\}$.
In a suitable basis the lower-left block is
$Q_r\oplus0_{d-r}$ for any prescribed invertible
$Q_r$, taking the zero block if $r=0$. If $r=d$, there exists a
list $u$ of $d$ columns with $(u,Au)$ invertible, and each such
list gives a basis of determinant $\det(u,Au)/\det Q_d$.
If $r<d$, any nonzero determinant is possible, with the trailing
$(d-r)\times(d-r)$ submatrices of both diagonal blocks equal to
$\lambda I$ for a minimizing $\lambda$.
\end{lemma}
\begin{proof}
Choose a list of maximal length $u=(u_1,\ldots,u_s)$ for which $(u,Au)$
is independent and let $H$ be its span. For every $\mu\in k$ the
vectors $(A-\mu I)u_i$ are independent, so $s\le r$. If $s=d$,
the basis $(u,AuQ_d^{-1})$ has the asserted block and determinant.

Suppose $s<d$. Maximality gives $Ax\in H+kx$ for every $x\notin H$.
Applying this to $x$ and $x+h$, $h\in H$, yields $Ah\in H+kx$.
Since $\dim(V/H)\ge2$, two independent classes give $AH\subseteq H$.
The induced map on $V/H$ preserves every line and is therefore
scalar, say $\lambda I$ (apply it to basis vectors and their sums).
Put $B=A-\lambda I$ and $v_i=Bu_i$. Then $\im B\subseteq H$,
and $(u,v)$ is a basis of $H$.

If $\rank B>s$, choose $x\notin H$ with $Bx\notin\langle v_i\rangle$,
since the vectors outside $H$ span $V$. Some $u_i$ has nonzero
coefficient in $Bx$. Choose $y$ independent of $x$ modulo $H$.
In $H/\langle u_j,v_j:j\ne i\rangle$, the classes of $Bx,v_i$
form a basis. Replacing $y$ by $y+u_i$ if necessary makes $Bx,By$
independent in this quotient. Replacing $u_i$ in the list by
$x,y$ now gives $s+1$ independent pairs for $B$, hence for $A$,
a contradiction. Thus $s\le r\le\rank B\le s$.

Since $V=\langle u_i\rangle\oplus\ker B$, complete $(u,v)$ by two
lists $z_1,z_2$ of $d-r$ vectors each in $\ker B$. The basis
$(u,z_1\,;\,vQ_r^{-1},z_2)$ gives the required blocks by
$Au=\lambda u+v$ and $Az_j=\lambda z_j$, with empty lists omitted
when $r=0$. Scaling one column of $z_1$ adjusts the determinant.
\end{proof}

We call the case $r=d$ full rank and the two parts of the corner
the active and inactive blocks. For splittings $V=U\oplus AU$
in the full-rank case, compare
\cite[Corollary~2.4]{AggarwalRam2022} over finite fields and
\cite{KnuppelNielsen2003} for invertible maps.

Put $B_*=C_{T^q-1}$ for odd $q$ and $B_*=C_{1+T+\cdots+T^q}$ otherwise.
Then $\det B_*=1$ and $B_*^\ell=I$ for $\ell=q$ or $q+1$, respectively.
Since $\ell$ is odd, $\chi_{B_*}$ divides the squarefree polynomial
$T^\ell-1$ modulo two.
For $\mathcal A_J(U)=\{J,U\}$, telescoping to $B_*^\ell U+UB_*^\ell=2U$
gives over $\Q$
\begin{equation}\label{eq:odd-order-anticommutator}
 2\mathcal A_{B_*}^{-1}(U)
 =\sum_{i=0}^{\ell-1}(-1)^i B_*^{\ell-1-i}UB_*^i.
\end{equation}

We use that $U\mapsto PU+UQ$ has eigenvalues the pairwise
sums of those of $P,Q$, by putting $P,Q$ in upper and lower
triangular form, respectively, over an algebraic closure and using
matrix units.

\begin{lemma}\label{uniform-scalar-odd-corners}
Over an odd prime field, for each $1\le u<q$ there is an $F_u$ of
rank $u$ whose zero eigenvalue is semisimple and whose nonzero eigenvalues
are all one, with $\mathcal A_{B_*}+R_{F_u}$ invertible, where
$R_V(U)=UV$. For every $\omega\ne0$ there is also an $F$ of determinant
$\omega$ with $\mathcal A_F$ and $\mathcal A_{B_*}+R_F$ invertible.
\end{lemma}
\begin{proof}
Write $B_*=C_{T^q}+ve_q^t$ with $v=e_1$ for odd $q$ and
$v=-(1,\ldots,1)^t$ for even $q$. Project onto the first $u$ or
$u-1$ coordinates, respectively, by $P$. Put $F_u=P-ve_q^t$.
For odd $q$ this is idempotent with image $\im P$. For even $q$
it is unipotent on its image $\im P\oplus\langle v\rangle$, fixing
$\im P$ and sending $v$ to $v+Pv$. In both cases the image complements
the kernel. Since $B_*+F_u=C_{T^q}+P$ is triangular with diagonal
in $\{0,1\}$ and $B_*$ has odd order, the spectral sums of $B_*$
and $B_*+F_u$ are nonzero, as required.

For full rank put $F=-B_*+zE_{1q}$. Now $B_*+F$ is square-zero,
and expansion down the last column changes only the constant term
of $\chi_{-B_*}$, with slope $\pm1$ by the subdiagonal. Prescribe
$\det F=\omega$. Thus $\chi_F=T^q-\omega$ for odd $q$ and
$(T+1)\chi_F=T^{q+1}+(\omega-1)T+\omega$ for even $q$.
Neither polynomial has opposite roots since its even part is a
nonzero constant. Thus $\mathcal A_F$ too is invertible.
\end{proof}

In both constructions we take $\Lambda=\lambda V$ with
$0\ne\lambda\in\Z$, $\gcd(\lambda,Ne)=1$ and $V\in\SL_q(\Z)$.
By Lemma~\ref{matrix-scalar-recovery} only primes dividing $mc\lambda$
can obstruct \eqref{eq:second}.

\begin{proposition}\label{uniform-scalar-odd-preparation}
At an odd prime $p\mid mc\lambda$, suppose $J$ is similar modulo $p$
to a nonzero multiple of $B_*$. For every target there are a
determinant-one basis and residues of $M,L_0$ for which
\eqref{matrix-scalar-first} holds and $\Phi$ is onto modulo $p$.
\end{proposition}
\begin{proof}
Work modulo $p$. Both $N,e$ are units and $mc\Lambda^2=0$.
Thus $D_0=\gamma J^2$ with $\gamma=e/N$. Take $M=\gamma J/2$.
Then \eqref{matrix-scalar-first} reads $\{F,L_0\}=\Delta$, and
\eqref{eq:fixed-tail-image} gives
\[
 N^{-1}\Phi(U,2eU)=(\gamma/2)\mathcal A_J(U)+dUF .
\]
Write $J=jPB_*P^{-1}$ and take $F=\rho P F_*P^{-1}$ with
$\rho=\gamma j/(2d)$ if $d\ne0$, $\rho=1$ otherwise. Use
Lemma~\ref{uniform-scalar-odd-corners} for $F_*$ of the required rank,
or zero in rank zero. For $d\ne0$ the displayed operator becomes
$(\gamma j/2)(\mathcal A_{B_*}+R_{F_*})$ in the $P$-basis.
For $d=0$ use \eqref{eq:odd-order-anticommutator}. Thus $\Phi$ is onto.

In full rank prescribe $\det F_*$ so that $\det F=\det(u,Au)$
for a splitting basis. Lemma~\ref{general-even-corner} realizes
$F$ in a determinant-one basis, and $\mathcal A_F$ is invertible.
In proper rank write $Q^{-1}FQ=F_1\oplus0$ using image and kernel.
Realize this corner in a basis of determinant $(\det Q)^2$ by the
same lemma, then postmultiply the basis by $\diag(Q^{-1},Q^{-1})$.
This gives determinant one, corner $F$ and zero inactive block in
$Q^{-1}\Delta Q$. Hence the equation for $L_0$ in the $Q$-basis has
zero inactive right side. On the remaining blocks the spectral
sums are $\rho$ or $2\rho$, both nonzero. In rank zero the target
is scalar and the equation reads $0=0$.
\end{proof}

\subsection{All weights odd or a scalar target modulo two}\label{sec:first-even}
Write $B=B_*$. Modulo two, \eqref{matrix-scalar-first} involves commutators.

\begin{lemma}\label{arbitrary-companion-prefix}
For a nonscalar target over $\F_2$ we can choose a lower-left
block $G$ with $\im\ad_G+\im\ad_{\bar B}=\{T:\tr T=0\}$.
\end{lemma}
\begin{proof}
Put $f=\chi_{\bar B}$. By Lemma~\ref{general-even-corner} take
$G=I_s\oplus0$ in proper rank and $G=C_{f+T}$ in full rank,
since $f(0)=1$. A map commuting with $\bar B$ acts on $\F_2[X]/(f)$
by multiplication by its value $z$ at $1$. If it also commutes
with $G$, it preserves $P_s=\langle1,X,\ldots,X^{s-1}\rangle$,
either $\im G$ in proper rank or $\ker(\bar B-G)$ with $s=q-1$
in full rank, as only the last columns differ. Thus $z\in P_s$.
If $\deg z=k>0$, then $zX^{s-k}\notin P_s$ since $s<q$.
So the common centralizer is scalar, giving the result by
$(\im\ad_C)^\perp=\Cent(C)$ for the trace pairing. The same
argument for multiplication operators works for any monic $f$
and any unit multiple of $P_s$, by cancelling the unit.
\end{proof}

\begin{proposition}\label{thm:scalar-recovery}
Under \eqref{gn:C0} with $a,b$ odd put $u=\gcd(c,2)$. For $q\ge2$
every $A=\tau I+uA_1$ in $M_{2q}(\Z)$ is represented by $Q_{a,b,c}$.
\end{proposition}
\begin{proof}
Take $J=uB$ and choose $\lambda$ by
\[
 2c\lambda\equiv u\pmod{|N|},\qquad\lambda\equiv1\pmod{|e|}.
\]
Require $\lambda$ odd except when $u=2$ and $\bar A_1$ is scalar,
in which case take $\lambda\equiv2\pmod4$. These conditions are
compatible since $\gcd(N,2ce)=1$ and $e$ is odd.
Take $V=B$ for scalar $\bar A_1$. Otherwise choose $V\in\SL_q(\Z)$
congruent to $B$ modulo $|N|$ with $\tr\bar V=\tr\bar A_1+\tr\bar J$,
using Lemma~\ref{sl} with the companion of $T^q+1$ or
$T^q+T^{q-1}+1$ modulo two. Thus $2c\Lambda\equiv J\pmod{|N|}$.

At the odd primes dividing $mc\lambda$ apply
Proposition~\ref{uniform-scalar-odd-preparation}. Combine the
prescribed bases and residues of $L_0$ with those at two below by
Lemma~\ref{sl} and the Chinese remainder theorem. Any integral solution
$M$ then has the required odd residues by \eqref{eq:odd-order-anticommutator}.

For odd $\lambda$, put $G=F/u$. Dividing \eqref{matrix-scalar-first}
by $u$ and reducing modulo two gives
\[
 [\bar B,\bar M]+[\bar G,\bar L_0]
 =\overline{\Delta/u}+\bar u\bar B^2+\bar V^2
\]
by \eqref{eq:K}, since $e,m,N,c/u$ are odd. For nonscalar $\bar A_1$
choose $\bar G$ by Lemma~\ref{arbitrary-companion-prefix} applied to
$\bar A_1$. The right side is traceless by the choice of $\bar V$,
as $\tr\overline{\Delta/u}=\tr\bar A_1$ and $\tr X^2=\tr X$ over
$\F_2$. For scalar $\bar A_1$ we have $u=1$ and the right side vanishes.
Thus the congruence is soluble. Once $L_0$ is fixed,
\eqref{eq:odd-order-anticommutator} absorbs the even error by
adjusting $M$ integrally, possibly changing $\bar M$.

For even $\lambda$ write $A=\tau I+4A_2$ with $\tau$ chosen afresh.
Here $J=2B$, $V=B$ and $D_0=4\gamma B^2$ with
$\gamma=(e+mc(\lambda/2)^2)/N$ an odd integer by \eqref{eq:K}
applied to $B,(\lambda/2)B$. Set $G_2=F/4$ and $M=Z+2M'$ with
$Z=B^{\pm1}$. Dividing by four leaves
\[
 \mathcal A_B(M')+\{G_2,L_0\}=\Delta/4+\gamma B^2-BZ .
\]
For scalar $\bar A_2$ take $Z=B$, giving zero on the right modulo two.
Otherwise choose $\bar G_2$ by Lemma~\ref{arbitrary-companion-prefix}
and make the right side traceless modulo two by the choice of $Z$,
since $\tr\bar B^2=\tr\bar B=q+1$ and $\tr I=q$ in $\F_2$.
The same argument gives $L_0$ and an integral $M'$, now with $\bar M=\bar Z$.

It remains to check \eqref{eq:second} at two.
For odd $\lambda$ the image contains $uM_q(\Z_{(2)})$ by
Lemma~\ref{matrix-scalar-recovery} since $c/u$ is odd. This settles $u=1$.
For even $\lambda$, evaluate \eqref{eq:fixed-tail-image} at
$U=2U'$ and $U=P(M)$, $P\in\Z[T]$. Since $4\mid F$ and $J=2B$, the values are even.
Their halves reduce to $[\bar M,\overline{U'}]$ and $\bar P(\bar M)\bar B$.
They span $\im\ad_{\bar M}+\Cent(\bar M)$ since $\bar M=\bar B^{\pm1}$
and $\Cent(\bar B)=\F_2[\bar B]$. In an eigenbasis the distinct
eigenvalues give all off-diagonal and diagonal matrices, respectively.
Rank is unchanged by field extension, so the halves have a unit
maximal minor at two. Thus $2M_q(\Z_{(2)})\subseteq\im\Phi$ here too.

For $u=2$ put $l=\bar L$. Then $F,c$ and hence $K$ are even.
Using $aR^2+bT^2=eL^2-md\{L,M\}+mhM^2$ gives
\[
 \bar W=\bar\tau I+l^2+[l,\bar M],\qquad
 \overline{\mathcal E}=[l,\bar W]=[\bar M,l^2]=\bar\Phi(l^2,0).
\]
Thus a lift of $(l^2,0)$ leaves an even error, absorbed at two as
just proved. Lemmas~\ref{sl} and~\ref{matrix-scalar-recovery}
give the representation after conjugating back.
\end{proof}

\subsection{One even weight and a nonscalar target modulo two}\label{sec:second-even}
Work now over $\F_2$. We need, for $Q=\bar F$ and $T=\bar\Delta$, matrices $H,L$
of disjoint spectra and a matrix $h_0$ such that
\begin{equation}\label{eq:binary-construction}
 T=Q^2+[Q,h_0]+H^2+L^2,\qquad
 \Cent(Q)\cap\Cent(H+L)=\F_2 I.
\end{equation}
The intersection controls \eqref{matrix-scalar-first} and the
spectra control \eqref{eq:second}. Write $\phi=e_d^t$.
\begin{lemma}\label{differential-carrier}
Let $d\ge3$ and $\varepsilon\in\F_2$, excluding $(d,\varepsilon)=(3,1)$.
In $\F_2[X]/(f)$ take
\[
 f=\begin{cases}
 X^d+X+1&\varepsilon=1,\\
 X^d+1&\varepsilon=0,\ d\text{ odd},\\
 X^d+X^3+X^2+1&\varepsilon=0,\ d\text{ even}.
 \end{cases}
\]
Let $C=C_f$, let $D$ differentiate representatives of degree $<d$,
and put $S=C^{-1}$, $H=C+D$, $L=H+S$. Then $H,L$ have disjoint
spectra and $H^2+L^2=u\psi$, where $u=X^{-1}f'$ is a unit,
$\psi(g)=g(0)$ on the same representatives and $\psi u=\varepsilon$.
\end{lemma}
\begin{proof}
Each $f$ is squarefree. In the first case $f'=1$ or $f+Xf'=1$,
and in the other cases $f'$ is a monomial. Differentiating $Xg$
before and after reduction gives $[C,D]=I+f'\phi$, where $\phi=e_d^t$
extracts the leading coordinate. Also $\phi S=\psi$ since $f(0)=1$.
Hence
\[
 H^2+L^2=S^2+S[C,D]S=u\psi,\qquad
 \psi u=\tr S^2=\tr S=\varepsilon
\]
since $\chi_S=X^df(1/X)$ has coefficient $\varepsilon$ at $X^{d-1}$.

Suppose $t$ is a common eigenvalue over $\overline{\F}_2$.
On the polynomial ring put $E=D+X+t$, so $E^2$ is multiplication
by $(X+t+1)^2$ since $D^2=0$ and $[D,X]=I$. Eigenvectors give
nonzero polynomials $p,g$ of degree $<d$ with
\[
 Ep=f,\qquad E(Xg)=(a+bX)f.
\]
Indeed $Ep$ is divisible by $f$ and can be normalized by its leading
term, while $E(Xg)=XEg+g$ vanishes modulo $f$ by the equation for $L$.
Apply $E$ again and evaluate at $\alpha=t+1$. This gives
$f(\alpha)+f'(\alpha)=0$ and then $bf(\alpha)=0$. Squarefreeness
implies $b=0$. Since $E$ is injective by leading terms, $Xg=ap$,
so $p(0)=0$. Comparing constant and linear coefficients in $Ep=f$
gives $p_1=1$ and $t=\varepsilon$, where subscripts denote coefficients.
For $t=0$ this contradicts $f(1)+f'(1)=1$. For $t=1$ the quadratic
and cubic coefficients give $f_2+f_3=p_1=1$, whereas $f_2=f_3=0$.
\end{proof}

\begin{lemma}\label{binarychoices}
Equation \eqref{eq:binary-construction} is soluble with the stated
spectral condition in the following cases, $d\ge2$.
\begin{enumerate}[label=\textup{(\roman*)},nosep]
\item $Q=Q_r\oplus0_{d-r}$ with $Q_r$ cyclic and invertible,
$1\le r<d$, and the inactive $(d-r)$-square block of $T$ zero.
\item $Q=C_f$ has trace one and $f(0)=f(1)=1$, with arbitrary $T$.
\end{enumerate}
\end{lemma}
\begin{proof}
\emph{Proper rank.} Both cross blocks are free in $\im\ad_Q$ by
invertibility of $Q_r$.
For $d=2$ take $H=T_{1,1}Q$ and $L=E_{12}+E_{21}+E_{22}$. Since
$L^2=L+I$, the diagonal of $Q^2+H^2+L^2$ is $(T_{1,1},0)$ and $L$
has no binary eigenvalue.
Commuting with $Q$ forces diagonality and commuting with $H+L$
equates the diagonal entries.

Let $d\ge3$. For a cyclic vector $u_0$ of $Q_r$ define a row $\beta$
on the active space by
$\beta Q_r^ju_0=\tr(Q_r^j(Q_r^2+T_{aa})),\ 0\le j<r$,
where $T_{aa}$ is the active block. We seek $H,L$ of disjoint spectra
with $H^2+L^2=u\psi$. Identify the active space with an $r$-space $W$
taking $u_0$ to $u$ and $\beta$ to $\psi|_W$. This is possible if
$\psi u=\beta u_0$ and $(\psi|_W=0)\Leftrightarrow(\beta=0)$.
Match bases of the kernels, starting with $u_0,u$ if their common
value is zero. For nonzero rows match also vectors of value one,
using $u_0,u$ themselves when their value is one. Transport $Q,T$ by this same
change of basis on the entire space. Then
$T+Q^2+H^2+L^2$ has zero inactive block and active block orthogonal
to $\Cent(Q_r)=\langle Q_r^j:0\le j<r\rangle$, hence lies in
$\im\ad_Q$. It remains to force the common centralizer to be scalar.

Except when $(d,\beta u_0)=(3,1)$, use
Lemma~\ref{differential-carrier} with $\varepsilon=\beta u_0$.
If $\varepsilon=1$ take $W=uP_r$. Otherwise $u=X^{d-2}$ in odd
degree and $u=X$ in even degree. Thus $1,u,\ldots,u^{d-1}$ permute
the monomial basis, since in odd degree $X^d=1$ and $\gcd(d,d-2)=1$.
For $\varepsilon=0$ take $W=\langle u,\ldots,u^r\rangle$ if $\beta=0$ and
$W=\langle1,u,\ldots,u^{r-1}\rangle$ otherwise (then $r\ge2$).
In all cases $u\in W$ and $\psi|_W$ has the required property.
Choose any complement. A map commuting with $S=C^{-1}$ is a
multiplication operator, and commuting with $Q$ forces it to preserve
$W$. It is scalar by the proof of Lemma~\ref{arbitrary-companion-prefix}
with generator $X$ for $\varepsilon=1$ and $u$ otherwise.

Finally let $d=3$, $\beta u_0=1$. Take
$H=E_{12}+E_{21}+E_{23}+E_{31}$ and $L=H+I+J_3$.
Multiplication gives $H^2+L^2=E_{22}$, and the characteristic
polynomials are $X^3+X+1$ and $X^3+X^2+1$, respectively.
These distinct cubics have no binary root, hence are coprime.
Here use $u=e_2$ and $\psi=e_2^t$. For $r=2$ use $W=\ker e_3^t$.
For $r=1$ take $W=\langle e_2\rangle$ with inactive space
$\ker(e_2^t+e_3^t)$. Either way a matrix commuting with $Q,H+L$
preserves the indicated hyperplane and commutes with $J_3$.
Thus the defining row $\omega$ of the hyperplane and its translates
$\omega J_3,\omega J_3^2$ are left eigenvectors for the same eigenvalue.
They form a basis since $\omega$ ends in one, proving scalarity.

\emph{Full rank.}
The row $\phi Q^j$ has its first one in position $d-j$ for $0\le j<d$
by the subdiagonal convention. Choose $w$ by $\phi Q^jw=\tr(Q^jT)$, so
$T+w\phi\in\im\ad_Q$ by trace duality with $\F_2[Q]$.
In each construction $H+L+Q$ is a scalar plus $v_0\phi$, $v_0\ne0$.
A matrix $Z$ commuting with $Q,H+L$ thus preserves $\ker\phi$,
so $\phi Z=c\phi$. Then $\phi Q^j Z=c\phi Q^j$ for all $j$,
giving $Z=cI$ by the row basis above.

First suppose $w\ne0$ and $(d,w)\ne(2,e_1)$. Take $H=Q$ if
$\phi w=1$, or $H=C_{X^d+X+1}$ if $\phi w=0$ (then $d\ge3$).
Neither has a binary eigenvalue. Write $H=Q+v\phi$ and set
$L=(v+w)\phi$. By traces $\phi v=1+\phi w$, and $v=0$ if $\phi v=0$.
Thus $v\phi,L$ are idempotent and $H+L+Q=w\phi$, giving
$H^2+L^2=Q^2+[Q,v\phi]+w\phi$.

For $w=0$ take $H=Q$, $L=e_1\phi$ with $L^2=0$. For $d=2$, $w=e_1$,
take $H=Q$, $L=I+e_1\phi$. Then $L^2=I$ and $I+w\phi$ is orthogonal
to $I,Q$ as $\tr Q=\phi Qe_1=1$. Both give the required congruence
modulo $\im\ad_Q$ and only binary eigenvalues for $L$.
\end{proof}

\begin{proposition}\label{binary-only-integral-assembly}
Let $q\ge2$. Assume \eqref{gn:C0}, with $a,b$ odd and $c$ even.
Every $A\in M_{2q}(\Z)$ that is nonscalar modulo two is represented
by $Q_{a,b,c}$.
\end{proposition}
\begin{proof}
Choose $\lambda$ odd with $2c\lambda\equiv1\pmod{|N|}$ and
$\lambda\equiv1\pmod{|e|}$.
By Lemma~\ref{general-even-corner} prescribe
$f=\bar F=C_g\oplus0_{q-u}$ in a binary basis with active rank $u>0$
and $g=X^u+X^{u-1}+1$ for $u\ge2$, $g=X+1$ for $u=1$.
In both cases $\tr C_g=1$. Since the inactive block of $\bar\Delta$
is zero in proper rank, Lemma~\ref{binarychoices} gives
\eqref{eq:binary-construction} for $f,\bar\Delta$.
Call the matrices of disjoint spectra $H,H'$ and put
$S_0=H+H'$, $\bar J=f+S_0$, $\bar M=H'$ and $\bar L_0=h_0+H'+\bar J$.
Then $\Cent(\bar J)\cap\Cent(f)=\Cent(S_0)\cap\Cent(f)=\F_2 I$.
Since $\bar D_0=\bar J^2$, we obtain \eqref{matrix-scalar-first} modulo two from
\[
 \bar\Delta+\bar J^2=[f,h_0]+[S_0,H']+[f,S_0]
 =[\bar J,\bar M]+[f,\bar L_0].
\]
Change both halves alike to put $\bar J$ in rational canonical form,
conjugating all the data together.

Let $P_o$ be the product of odd primes dividing $mc\lambda$ and
$g_A>0$ the gcd of the off-diagonal entries and diagonal differences
of $A$. Thus $p\mid g_A$ exactly when $A$ is scalar modulo $p$.
In particular $g_A$ is odd. For $W_0=3|N|P_o g_A$ lift $\bar J$ to an upper
Hessenberg $J$ diagonally similar to $B_*$ modulo $W_0$, with
subdiagonal weights $1$ within companion blocks and $2$ at joins.
These weights are units modulo $W_0$, so choose consecutive diagonal
ratios accordingly and lift entries on and above the diagonal by the
Chinese remainder theorem. The columns $J^ie_1$, $0\le i<q$, form a
triangular matrix with diagonal the successive partial products of the
weights, making $e_1$ cyclic at every odd prime.

As $\det B_*=1$, lift $J\bmod W_0$ to $V\in\SL_q(\Z)$ by
Lemma~\ref{sl}. Then $\Lambda=\lambda V$ satisfies $J\equiv2c\Lambda\pmod{|N|}$.
At $p\mid P_o$ prescribe the target basis
and $M,L_0$ by Proposition~\ref{uniform-scalar-odd-preparation}.

Write \eqref{matrix-scalar-first} as
$\Theta(M,L_0)=\{J,M\}+\{F,L_0\}=R_0$. We make $\Theta$ onto
at every odd prime. Only primes dividing $\delta=\det\mathcal A_J$
matter. By \eqref{eq:odd-order-anticommutator} $\delta$ is a unit
modulo $W_0$, hence nonzero. At any odd $p\mid\delta$ the target
is nonscalar and the basis still free. In full rank use the corner
of Lemma~\ref{uniform-scalar-odd-corners} with determinant that of a
splitting basis, so $\mathcal A_F$ is invertible. In proper rank use
$F=I_v\oplus0$ with $v>0$ by Lemma~\ref{general-even-corner}.
As $Fe_1=e_1$, any $Y$ killed by $\mathcal A_F,\mathcal A_J$ satisfies
$(I+F)Ye_1=0$, so $Ye_1=0$ as $p$ is odd. Thus
$YJ^ie_1=(-1)^iJ^iYe_1=0$ and $Y=0$ by cyclicity. This proves
surjectivity by self-adjointness for the trace pairing.

Lift the target bases by Lemma~\ref{sl}. The map
$(U_1,U_2,z)\mapsto\Theta(U_1,U_2)+zF$ is onto over $\Z$ by
Smith normal form. Indeed, modulo two trace duality and the common
centralizer condition give all traceless matrices from $\Theta$,
while $\tr f=1$, and odd primes were handled above. Choose $M_0,L_*$
with the prescribed residues modulo $2P_o$. Take $(U_1,U_2,z)$ mapping
to $(R_0-\Theta(M_0,L_*))/(2P_o)$, an integral matrix. As $\{F,I\}=2F$,
$M=M_0+2P_oU_1$, $L_0=L_*+2P_oU_2+zP_oI$ solve the first equation,
preserving all prescriptions except possibly $\bar L_0$, which
does not enter $\Phi$.

Finally $\bar\Phi(B,0)=[H',B]+B(f+\bar J)=H'B-BH$ ranges over
all matrices by disjointness of the spectra. Surjectivity at
$p\mid P_o$ persists by the prescribed residues. These primes and
two suffice by Lemmas~\ref{matrix-scalar-recovery} and~\ref{sl}.
Conjugate back to recover the original target.
\end{proof}

\section{Reduction to binary forms in odd order}\label{sec:odd}
Write $n=2m+1\ge5$ and assume \eqref{gn:C0} with $a,b$ odd.
We first lift a representation modulo $2|abc|$ by matching the
diagonal traces, then construct the required local data.

\subsection{Rectangular blocks and the integral lift}
For $m\ge1$ put
\[
 E=E_m=\binom{I_m}{0},\quad F=F_m=\binom{0}{I_m},\qquad
 \rho(X)=(X_{m+1,1},\ldots,X_{m+1,m}).
\]
A basis giving $X_{12}=E$, $Y_{12}=F$ is a \emph{frame} for
$(X,Y)$. Over a field, if $W$ is its lower space, then
\begin{equation}\label{eq:hyperplane}
 W+XW=W\oplus\langle e_1,\ldots,e_m\rangle,\qquad
 \rho(X)=0\ \Longleftrightarrow\ X(W+XW)\subseteq W+XW .
\end{equation}
Indeed $E$ gives the first equality, and $\rho(X)$ lists the
last upper coordinates of $Xe_1,\ldots,Xe_m$.

\begin{lemma}\label{lem:odd-rectangular-isomorphism}
Over any commutative ring $R$ the map
$(U,V)\mapsto(EU+FV,UE+VF)$ identifies $M_{m,m+1}(R)^2$ with the pairs
$(P,S)\in M_{m+1}(R)\times M_m(R)$ satisfying
$\operatorname{tr}P=\operatorname{tr}S$. Its inverse uses integer
coefficients and no division.
\end{lemma}
\begin{proof}
The traces agree by cyclicity. Put $v_{0j}=0$. The equations are
\[
 v_{mj}=p_{m+1,j},\qquad u_{ij}=p_{ij}-v_{i-1,j},\qquad
 v_{i,j+1}-v_{i-1,j}=s_{ij}-p_{ij}\quad(1\le i,j\le m),
\]
where the first two rules include $j=m+1$. Solve the recurrence
along diagonals from row zero for $i\le j$ and from row $m$ backwards
for $i>j$. The only overlap is $v_{m,m+1}$, where summing the $i=j$
equations gives $p_{m+1,m+1}+\tr S-\tr P=p_{m+1,m+1}$, as required.
\end{proof}

Write $(a_1,a_2,a_3)=(a,b,c)$, $\eta=abc$, $N=2|\eta|$,
$\Gamma=bE+aF$ and $d=ab+c(a^3+b^3)$. A representation
$\sum_i a_iX_i^2=A$ over a residue ring, with
$X_i=\left(\begin{smallmatrix}H_i&V_i\\W_i&K_i\end{smallmatrix}\right)$,
is \emph{prepared} if $\rho(X_1)$ is primitive, $(V_1,V_2,V_3)=(E,F,\Gamma)$
and for some scalar $\sigma$ we have
\begin{equation}\label{eq:paired-relations}
 bH_1+aH_2-H_3=\sigma I_{m+1},\qquad
 bK_1+aK_2-K_3=(1-\sigma)I_m.
\end{equation}
Put $\tau=\tr A_{11}-\tr A_{22}$ and
$g=\sum_i a_i(\tr H_i^2-\tr K_i^2)$. Necessarily $g=\tau$
by cyclicity of rectangular traces.
\begin{lemma}\label{lem:odd-weighted-rectangular-map}
Suppose $r=(b^2c,a^2c,-ab)$ is primitive and the corners and
\eqref{eq:paired-relations} are fixed over a commutative ring.
If $g=\tau$, the upper-right block is correct, and the other
blocks are correct modulo $(\eta)$, changing the $W_i$ suffices
to represent $A$ exactly.
\end{lemma}
\begin{proof}
The diagonal increments from changing the $W_i$ are
$\bigl(\sum a_i V_i\delta W_i,\sum a_i\delta W_iV_i\bigr)$.
By Lemma~\ref{lem:odd-rectangular-isomorphism} this map onto the
equal-trace pairs amounts to the two rows $(a,0,bc),(0,b,ac)$
acting entrywise. Their cross product $-r$ is primitive, so
adjoining a row pairing to one with $-r$ gives a matrix of determinant
one. Thus both inverse operations preserve $(\eta)$.
The two diagonal errors have equal trace since $g=\tau$.
Increments in $(\eta)$ therefore correct the diagonals. The remaining lower-left error is still in
$(\eta)$. Adding $r_iT$ to $W_i$ changes only that block, by
$\sum_i a_ir_i(TH_i+K_iT)=\eta\bigl(\sigma T+(1-\sigma)T\bigr)=\eta T$
since $(a_ir_i)_i=\eta(b,a,-1)$. This suffices even for a zero divisor $\eta$.
\end{proof}

\begin{proposition}\label{thm:uniform-odd-integer-recovery}
Let $n=2m+1\ge5$. If $A\in M_n(\Z)$ admits a prepared
representation modulo $N$ after an integral unimodular change
of basis, then $Q_{a,b,c}$ represents $A$ over $\Z$.
\end{proposition}
\begin{proof}
Work in the given basis and put
\[
 \alpha=a+cb^2,\quad \beta=b+ca^2,\quad
 V=\alpha E+\eta F,\quad U=\eta E+\beta F.
\]
Then $\beta V-\eta U=(\alpha\beta-\eta^2)E=dE$.
At primes dividing $a,b,c$, respectively, $d$ reduces to
$cb^3,ca^3,ab$ and $\beta$ reduces to $b,ca^2,b$.
Thus $\gcd(d\beta,\eta)=1$. Also $d$ is odd since $a,b$ are odd.

\smallskip\noindent\emph{Lifting the blocks.}
As $\gcd(d,N)=1$, lift $\sigma$ with $m+\sigma\equiv1\pmod{|d|}$.
Keep the corners and lift $K_1,K_2,W_i$ arbitrarily. Determine
$K_3$ by \eqref{eq:paired-relations} and throughout take
$H_3=bH_1+aH_2-\sigma I$. The upper-right equation becomes
\begin{equation}\label{eq:match-top}
 H_1V+H_2U=S,\qquad S=A_{12}+c\Gamma-VK_1-UK_2,
\end{equation}
since the scalar terms in the third source contribute $-c\Gamma$.

Complete the primitive row $\rho(X_1)$ modulo $N$ to a matrix in
$\SL_m$ by elimination at each prime power, scaling another row
to adjust the determinant since $m\ge2$. Lift by Lemma~\ref{sl}.
Use its first row in lifting $H_1$ and take the first column $z$
of its inverse, so $\rho(X_1)z=1$. The top and bottom maximal
minors $\eta^m,\beta^m$ of $U$ are coprime, so $U^t$ is onto
modulo every prime. Lemma~\ref{sl} gives an integral $L$ with $LU=I_m$.
For any lift of $H_2$, adding $(S-H_1V-H_2U)L$ solves
\eqref{eq:match-top} without changing residues modulo $N$.

\smallskip\noindent\emph{Matching the trace.}
With $r$ as in Lemma~\ref{lem:odd-weighted-rectangular-map},
shift $H_i,K_i$ by $ur_iI,-ur_iI$ with $u=2\eta k$.
This preserves the residues, the upper-right block and $\rho(X_1)$.
It replaces $\sigma$ by $\sigma+du$ since $br_1+ar_2-r_3=d$.
Using $(a_ir_i)_i=\eta(b,a,-1)$, the increment in $g$ is
\[
 2\eta u\bigl((m+1)\sigma+m(1-\sigma)\bigr)+\eta du^2
 \equiv4\eta^2k\pmod{|d|}.
\]
Choose $k$ to make $g\equiv\tau\pmod{|d|}$ since $\gcd(4\eta^2,d)=1$.
As $g\equiv\tau\pmod N$ still holds, $l=(\tau-g)/(2d)\in\eta\Z$.

Put $J=Ez e_{m+1}^{\mathsf T}$. Then $JE=0$, $J^2=0$,
$\tr J=0$ and $\tr(H_1J)=\rho(X_1)z=1$. Add
$l(\beta J,-\eta J,b^2J)$ to $(H_1,H_2,H_3)$.
The paired relations persist since $b\beta-a\eta=b^2$, and the
upper-right increment is $lJ(\beta V-\eta U)=ldJE=0$.
By \eqref{eq:paired-relations},
\[
 a\beta H_1-b\eta H_2+cb^2H_3=dH_1-cb^2\sigma I.
\]
Thus $g$ increases by $2l\tr((dH_1-cb^2\sigma I)J)=2ld=\tau-g$.
All blocks are still correct modulo $|\eta|$. Since pairwise
coprimality makes $r$ primitive,
Lemma~\ref{lem:odd-weighted-rectangular-map} completes the lift.
Conjugating back gives the result.
\end{proof}

\subsection{Preparation modulo two and four}
The power of two in $2|abc|$ is two or four according as $c$ is odd or even.
\begin{lemma}\label{dyadic}
When $c$ is odd, every target admits a prepared representation modulo two.
When $c\equiv2\pmod4$ it suffices for preparation modulo four
that $\bar A=X^2+Y^2$ over $\F_2$ in a frame with $\rho(X)\ne0$.
We call this a \emph{prepared pair}.
\end{lemma}
\begin{proof}
For odd $c$ work over $\F_2$.
Here $\Gamma=E+F$. Put $Q=A_{12}$, $\sigma=\tr A+m$,
$H_1=E_{m+1,1}$, $H_2=(Q+E+F,0)$ (adjoin a zero column)
and $K_1=K_2=0$.
Define $H_3,K_3$ by \eqref{eq:paired-relations}. Since $H_1F=0$, the upper-right block equals
$H_1F+H_2E+\Gamma=Q$. Also $\tr(T^2)=\tr T$ over $\F_2$, so
$g=(m+1)\sigma-m(1-\sigma)=\tr A=\tau$.
Lemma~\ref{lem:odd-weighted-rectangular-map} now applies with
$W_i=0$ initially, since $\eta=1$.

For even $c$ the binary frame has determinant one, since
$\F_2^\times=\{1\}$. Lift it by Lemma~\ref{sl} and work in the
resulting basis modulo four. Lift $X,Y$ with exact corners.
Set $V_3=\Gamma$, $W_3=0$ and define
$H_3,K_3$ by \eqref{eq:paired-relations}. The upper-right block is
independent of $\sigma$ since its two scalar terms sum to $-c\Gamma$.
For its even error $Q_0$ (target minus current value), add
$D=(0,Q_0)$ (prepend a zero column) to $H_2$ and $aD$ to $H_3$.
The increment is
$bDF+acD\Gamma=Q_0$ since $DF=Q_0$, $b$ is odd and $cD=0$.

The binary equation gives $g\equiv\tau\pmod2$. Increasing $\sigma$
by one replaces $H_3,K_3$ by $H_3-I,K_3+I$, so the increment in $g$
is $c(1-2\tr H_3-2\tr K_3)=2$ modulo four. Choose $\sigma$ to give
$g=\tau$. The norm is still correct modulo two and the row is
primitive. Since $ab$ is a unit and $(\eta)=(2)$,
Lemma~\ref{lem:odd-weighted-rectangular-map} completes the lift.
\end{proof}

Put $t=T^2+T$ and $q=t+1$, the squarefree monic quadratics over $\F_2$.
\begin{lemma}\label{lem:dyadic-opposite-row}
Every matrix over $\F_2$ of odd order $2m+1\ge3$ with squarefree
characteristic polynomial $f$ has a prepared pair with $Y$ invertible.
\end{lemma}
\begin{proof}
Such a matrix acts as multiplication by $T$ on
$\mathcal R=\F_2[T]/(f)$ since each irreducible occurs once.
If neither $q$ nor $t$ divides $f$, choose $\epsilon\in\F_2$ so that
$z=T+\epsilon$ is a unit, possible since $T(T+1)\nmid f$.
Frobenius on this product of fields conjugates the target to
multiplication by $T^2=z^2+\epsilon$. Put
$h=z^2+1$, $x=z^{-1}$ and $y=xh=z+z^{-1}$. Use the basis
\[
 (x,xh,\ldots,xh^m;\,1,h,\ldots,h^{m-1}).
\]
Indeed multiplying the list by $z$ gives polynomials of distinct
degrees $0,\ldots,2m$. The multipliers $X=x+1+\epsilon$, $Y=y+1$
have corners $E,F$ and $X^2+Y^2=z^2+\epsilon$.
Also $Y=q(T)/z$ is a unit. If $\rho(X)=0$, the hyperplane $W+XW$
of \eqref{eq:hyperplane} is invariant under $X$, hence under $x$
and its inverse $z$. But it contains $1$, cyclic for $z$, a contradiction.

Otherwise split off the plane $D$ of polynomial $q$ or $t$.
By induction the complement $C$ of order $2s+1$ has a prepared
pair $X,Y$ with $Y$ invertible if $s\ge1$. For $s=0$ take
$X=C+I$, $Y=I$, with empty lower list.
On the plane put $P=I+D^2$. Then $P^2+I=D^4=D$ since
$\chi_D\mid T^4+T$, so $P$ is nonscalar. Choose a plane basis
$f_0,g_0=Pf_0$ (a map fixing every line is scalar) and put
\[
 \widehat X=\begin{pmatrix}X&(0,e_{s+1})\\0&P\end{pmatrix},
 \qquad
 \widehat Y=\begin{pmatrix}Y&(e_1,0)\\0&I_2\end{pmatrix}.
\]
Their norm has diagonal blocks $C,D$ and hence squarefree
characteristic polynomial $f$, so it is similar to the target. Prepend $g_0,f_0$ to the upper and lower lists,
respectively. The corners follow from $\widehat Xf_0=g_0$ and
$\widehat Yf_0=f_0+e_1$. The first entry of $\rho(\widehat X)$ is one since
$\widehat Xg_0=e_{s+1}+Pg_0$, even for $s=0$. Also $\widehat Y$ is invertible.
\end{proof}

For a general target we isolate a squarefree block and two equal blocks.
\begin{lemma}\label{lem:squarefree-core-decomposition}
Every matrix $A$ of odd order over $k=\F_2$ has the form
\begin{equation}\label{eq:squarefree-core-target}
 A\sim\begin{pmatrix}C&H&G\\0&D&\Delta\\0&0&D\end{pmatrix},
 \qquad \chi_C=\prod_{v_f(\chi_A)\ {\rm odd}} f,
\end{equation}
where $v_f$ denotes the multiplicity of the monic irreducible $f$.
Thus $C$ has odd order
and squarefree characteristic polynomial. The two copies of $D$
may be absent.
\end{lemma}
\begin{proof}
For each indicated $f$ choose a simple submodule from a summand
$R/(f^e)$, $R=k[T]$, namely $(f^{e-1})/(f^e)$. Their sum gives $C$.
The quotient has square characteristic polynomial, hence for every
$f$ its elementary-divisor exponents have even sum. Pair the odd
exponents and pair each even one with zero. For each pair $r\ge u$
set $s=(r+u)/2$. In $R/(f^r)\oplus R/(f^u)$ the vector
$v=(f^{s-u},1)$ has annihilator $(f^s)$, since $r-(s-u)=s\ge u$.
Modulo $Rv$, the second generator equals $-f^{s-u}$ times the
first. Hence the quotient is cyclic of dimension $s\deg f$ and
is killed by $f^s$, so it too is $R/(f^s)$. This includes $u=0$.
Taking direct sums and lifting quotient bases gives the two
identical blocks $D$ in \eqref{eq:squarefree-core-target}.
\end{proof}

\begin{proposition}\label{thm:all-odd-binary-prepared}
Every matrix over $\F_2$ of odd order $n\ge5$ has a prepared pair.
\end{proposition}
\begin{proof}
Use Lemma~\ref{lem:squarefree-core-decomposition}. For $C$ of
order $2s+1\ge3$ take $X,Y$ from Lemma~\ref{lem:dyadic-opposite-row}.
For $C=[\lambda]$ take $X=\lambda+1$, $Y=1$ and $s=0$.
Thus $Y$ is invertible. Write $H,G$ in the resulting basis
$(e_1,\ldots,e_{s+1};w_1,\ldots,w_s)$, multiplying both on the left
by the inverse basis change. If $D$ is absent we are done.
Otherwise let $t$ be its size.
Put
\[
 K=J_t,\quad L=I+K,\quad E_0=e_1e_t^{\mathsf T},\quad
 B=X+xI,\quad T=(D-xI)L^{-1}
\]
with $x\in\F_2$ to be chosen. In the core and two tail blocks
(bases $g_j$ and $f_j$ respectively) take
\[
 \widehat X=\begin{pmatrix}X&R&0\\0&xI&I\\0&T&xI+\Delta\end{pmatrix},
 \qquad
 \widehat Y=\begin{pmatrix}Y&S&E_0\\0&0&K\\0&T&\Delta\end{pmatrix}.
\]
The tail of the norm is
$\left(\begin{smallmatrix}xI+LT&L\Delta\\0&xI+TL\end{smallmatrix}\right)$,
since the terms $\Delta T$ and $\Delta^2$ each occur twice.
The diagonal blocks are $LDL^{-1},D$. Thus the norm is the block
matrix in \eqref{eq:squarefree-core-target} multiplied on the left
by $\diag(I,L,I)$ and on the right by its inverse, provided
\[
 BR+YS+E_0T=HL^{-1},\qquad R+SK+YE_0+E_0\Delta=G .
\]
Eliminating $R$ leaves $YS+BSK$ equal to a known matrix.
Solve from right to left since $Y$ is invertible and column $j$
of $SK$ is column $j+1$ of $S$ (zero for $j=t$).

Use the basis
$(g_1,\ldots,g_t,e_1,\ldots,e_{s+1}; f_1,\ldots,f_t,w_1,\ldots,w_s)$.
Modulo the lower space, $\widehat Xf_j$ equals $g_j$ and
$\widehat Y f_j$ equals $g_{j+1}$ with $g_{t+1}=e_1$, by the
columns of $I,K,E_0$. The $w_j$ continue these prescribed corners.
For $s>0$ the old nonzero row survives on $e_1,\ldots,e_s$.
For $s=0$ we need $R\ne0$. As $Y=1$, elimination gives
$R+BRK=G+E_0(I+\Delta)+E_0TK+HL^{-1}K$.
Here $n=2t+1\ge5$, so $t\ge2$. Changing $x$ changes the right
side by $e_t^{\mathsf T}L^{-1}K$, whose penultimate entry is one
since $Ke_{t-1}=Le_t=e_t$. Thus we can make the right side
nonzero, forcing $R\ne0$.
\end{proof}

\subsection{Binary equations at odd primes}\label{sec:local}
Let $p$ be an odd prime, $e\ge1$, $R_e=\Z/p^e\Z$ and $k=\F_p$.
We use the next definition also on odd blocks of order $2m+1\ge3$.
For $A\in M_n(R_e)$ and $u,v\in R_e^\times$ a
\emph{controlled binary representation} consists of $X,Y,S$ with
\begin{equation}\label{eq:controlled}
 uX^2+vY^2=S^{-1}AS,\qquad X_{12}=E_m,\quad Y_{12}=F_m,
 \qquad \rho(X)\text{ primitive},\qquad S\in\SL_n(R_e).
\end{equation}
Over a field a \emph{prepared pair} allows any invertible $S$.

When $p^e\parallel abc$ with $e\ge1$, \eqref{gn:C0} leaves two units
and one zero in $R_e$. We use the following substitutions with
$L=\diag(0_{m+1},I_m)$.
\begin{equation}\label{eq:binary-weights}
\begin{array}{c|c|c}
 \text{zero weight in }R_e&(u,v)&(X_1,X_2,X_3)\\ \hline
 c&(a,b)&(X,Y,bX+aY-L)\\
 b&(a,ca^2)&(X,Y+a^{-1}L,aY)\\
 a&(cb^2,b)&(X+b^{-1}L,Y,bX).
\end{array}
\end{equation}

\begin{proposition}\label{local-reduction}
Assume \eqref{gn:C0} with $a,b$ odd. Let $n\ge5$ be odd and
$A\in M_n(\Z)$. If for every odd $p\mid abc$ the reduction of
$A$ over $R_e$, $e=v_p(abc)$, has a controlled representation
with the weights in \eqref{eq:binary-weights}, then $Q_{a,b,c}$
represents $A$ over $\Z$.
\end{proposition}
\begin{proof}
Each substitution in \eqref{eq:binary-weights} gives
$bX_1+aX_2-X_3=L$, corners $E,F,\Gamma$ and $\rho(X_1)=\rho(X)$.
Omitting the zero weight leaves $uX^2+vY^2$, so the representation
is prepared with $\sigma=0$. At two use Lemma~\ref{dyadic} and
Proposition~\ref{thm:all-odd-binary-prepared}. Lift the determinant-one
bases by Lemma~\ref{sl} and combine the sources and $\sigma$ modulo
$2|abc|$ by the Chinese remainder theorem. The row is primitive at
each factor, so Proposition~\ref{thm:uniform-odd-integer-recovery} applies.
\end{proof}

\section{Binary representations with nonzero reduction}\label{sec:nonzero}
With $p,k,R_e$ as in Section~\ref{sec:local}, let $a,b$ now denote
the two unit weights. For $A$ over $k$ of odd order with elementary
divisors $f_j^{e_j}$, put $S(A)=\bigoplus_{e_j\ {\rm odd}} C_{f_j}$,
retaining repetitions. Its order is odd by parity. We construct
pairs for simple summands, then recover $A$ from $S(A)$ by adjoining
even-dimensional blocks while controlling the basis determinant.

\subsection{Lifting with a prescribed determinant}
A pair is \emph{regular} if the differential
$dQ(H,K)=\bar a\{\bar X,H\}+\bar b\{\bar Y,K\}$ is onto over $k$.
The \emph{common anticommutant} $\mathcal C(X,Y)$ consists of the
matrices anticommuting with both sources over $k$. As $\tr(Z\{X,H\})=\tr(\{Z,X\}H)$,
\begin{equation}\label{eq:trace-annihilator}
 \im dQ_{X,Y}=\mathcal C(X,Y)^\perp,\qquad
 (X,Y)\text{ regular}\ \Longleftrightarrow\ \mathcal C(X,Y)=0 .
\end{equation}

The map $(S,T)\mapsto(ET-SE,FT-SF)$ on $M_{m+1}(k)\oplus M_m(k)$
is onto $M_{m+1,m}(k)^2$. Indeed its trace adjoint
$(U,V)\mapsto(-EU-FV,UE+VF)$ is injective by
Lemma~\ref{lem:odd-rectangular-isomorphism}. For a framed pair and $Z=\diag(S,T)$ we can therefore prescribe
\begin{equation}\label{eq:frame-tangent}
 ([X,Z]_{12},[Y,Z]_{12})=(ET-SE,FT-SF).
\end{equation}
For $j\ge1$, conjugation by $I+p^jZ$ adds $p^j([X,Z],[Y,Z])$
to the pair modulo $p^{j+1}$. Since $dQ([X,Z],[Y,Z])=[aX^2+bY^2,Z]$,
at norm zero we may cancel the corners of any variation without
changing its differential.

A change of frame can alter a nonscalar target. For
$y\in k^\times$ we say $C\in M_n(k)$ admits a \emph{determinant
variation} at $y$ if for each $\delta\in k^\times$ there exist,
over $k[\epsilon]/(\epsilon^2)$, a basis $P$ and a pair $X,Y$ with
\[
 \det P=\delta(1+\epsilon),\qquad
 aX^2+bY^2=P^{-1}CP,\qquad X_{12}=E,\quad Y_{12}=F,
\]
with $X,Y$ reducing to a regular prepared pair with $Y+yI$ invertible.

\begin{lemma}\label{thm:odd-controlled-finite-lift}
A determinant variation gives a controlled representation of
every lift of $C$ to every $R_e$, for any lifts of the two weights.
If $C$ has a simple direct summand, a regular prepared pair over
$k$ with $Y+yI$ invertible suffices for a determinant variation.
\end{lemma}
\begin{proof}
Use $\delta=1$, writing $P=P_0(I+\epsilon T_0)$, with residue
sources $X_0,Y_0$ and $A_0=P_0^{-1}CP_0$. The map
\[
 (G,H,T)\mapsto\bigl(dQ_{X_0,Y_0}(G,H)-[A_0,T],\tr T\bigr),
 \qquad G_{12}=H_{12}=0,
\]
is onto. Indeed regularity gives any first component without
corner constraints. By \eqref{eq:frame-tangent} choose $T$ block diagonal
so that adding $([X_0,T],[Y_0,T])$ to this preimage cancels both corners.
The added differential is $[A_0,T]$. To vary the trace independently
use the coefficients of $\epsilon$ in $X,Y$ together with $T_0$.
Their image is $(0,1)$, since the norm identity gives the first
component zero and $\det(I+\epsilon T_0)=1+\epsilon\tr T_0=1+\epsilon$.

For a lift $A$ of $C$, suppose $X,Y,B$ solve \eqref{eq:controlled} modulo
$p^j$ with residues $X_0,Y_0,P_0$. Lift them one digit, keeping the corners. The corrections
$X+p^jG,Y+p^jH,B(I+p^jT)$ work precisely when the displayed map
takes the value
$\bigl(B^{-1}AB-aX^2-bY^2,1-\det B\bigr)/p^j\bmod p$,
since $\det(I+p^jT)\equiv1+p^j\tr T\pmod{p^{j+1}}$.
This proves the lift by induction starting at $X_0,Y_0,P_0$.

For the last assertion, multiply the basis on the left by
multiplication by $z(1+\epsilon w)$ on the simple summand $K$,
acting identically elsewhere. This centralizes $C$ and multiplies
the determinant by $N_{K/k}(z)(1+\epsilon\operatorname{Tr}_{K/k}w)$.
For $[K:k]=d$ the norm is onto by cyclicity, being the power
$(p^d-1)/(p-1)$. The trace is a nonzero linear map since its
polynomial $\sum_{i=0}^{d-1}T^{p^i}$ has degree below $p^d$.
Thus we may prescribe the norm of $z$ and take $w$ of trace one.
\end{proof}

\subsection{Matrix pencils and maps between simple summands}
We join simple summands by upper triangular sources, using the
corner pencil to recover a frame with unchanged lower space.
Write $t=b/a$. On a line we can solve $ax^2+by^2=\lambda$ in $k$,
since $ax^2$ and $\lambda-by^2$ each take $(p+1)/2$ values.
\begin{lemma}\label{lem:constant-rank-pencil-frame}
If $sA-zB$ of size $(m+1)\times m$ has rank $m$ at every
$[s:z]\in\mathbb P^1(\bar k)$, independent basis changes over $k$
take $(A,B)$ to $(E_m,F_m)$.
\end{lemma}
\begin{proof}
Write the row of signed maximal minors of $A-zB$ as
$\sum_{j=0}^m c_jz^j$. Since $A,B$ have full rank, $c_0,c_m$
are nonzero. The cofactor identity gives
$c_0A=c_mB=0$ and $c_jA=c_{j-1}B$ for $1\le j\le m$.
Let $U=\bigcap_j\ker c_j$. Then $U\subseteq\im A\cap\im B$,
since $\ker c_0=\im A$ and $\ker c_m=\im B$. The recurrence
gives $V=A^{-1}U=B^{-1}U$, so both $A,B$ map $V$ isomorphically
onto $U$. If $V\ne0$, the operator $(B|_V)^{-1}A|_V$ has an
eigenvalue over $\bar k$, contradicting the rank hypothesis.
Thus $U=0$ and the matrix $C$ with rows $c_0,\ldots,c_m$ is invertible.
The recurrence gives $CA=F_mH$, $CB=E_mH$ with $H$ invertible by rank.
Multiply on the right by $H^{-1}$ and reverse both bases.
\end{proof}

On each $V_i=k[T]/(f_i)$ with $f_i$ monic
irreducible let $A_i,X_i,Y_i$ be multiplication by $T,x_i,y_i$,
where $aX_i^2+bY_i^2=A_i$. Choose the same multipliers for equal
factors and allow at most one zero pair, necessarily on a line.
One may transpose all three matrices on a block, since multiplication
is self-adjoint for $(u,v)\mapsto\psi(uv)$ with any nonzero
linear functional $\psi$ on $V_i$. This pairing is nondegenerate
as $uV_i=V_i$ for $u\ne0$.

\begin{lemma}\label{lem:mixed-field-norm-surjective}
For $i\ne j$ the map
$\mathcal L_{ij}(R,S)=a(X_iR+RX_j)+b(Y_iS+SY_j)$ on pairs of
maps $V_j\to V_i$ is onto $\operatorname{Hom}_k(V_j,V_i)$. Its
kernel contains all pairs
\begin{equation}\label{eq:field-mixed-pair}
 R_D=t(Y_iD+DY_j),\qquad S_D=-(X_iD+DX_j),\qquad D:V_j\to V_i.
\end{equation}
Block upper triangular sources $X,Y$ with diagonal pairs $(X_i,Y_i)$
and norm $\diag(A_i)$ are regular provided any zero pair has a
nonzero incident off-diagonal block in either source.
\end{lemma}
\begin{proof}
A trace annihilator $H$ satisfies $HX_i=-X_jH$, $HY_i=-Y_jH$,
so $HA_i=A_jH$. Different simple modules force $H=0$. For equal
factors it is field-linear after identifying transposes, hence
multiplication by $h$ with $2x_ih=2y_ih=0$. Since $i\ne j$
at least one multiplier is nonzero, so again $H=0$. This proves
surjectivity. Substitution of \eqref{eq:field-mixed-pair} gives
$b([X_i,Y_i]D+D[Y_j,X_j])=0$.

A common anticommutant $Z$ commutes with the norm, hence has
blocks only between equal factors. For each such factor choose
a nonzero block $Z_{ij}$ maximizing $i-j$ if one exists. Only the
diagonal source blocks enter its equations, since the other terms
use $Z_{kj}$ with $k>i$ or $Z_{ik}$ with $k<j$. The argument above
excludes every factor with nonzero multipliers. The factor of a
zero pair occurs only once, since equal factors use identical
multipliers. A scalar supported on that line vanishes by the equation on a nonzero incident block. Now use
\eqref{eq:trace-annihilator}.
\end{proof}

At $[u:v]$ consider the pencils $u(X_l)_{12}-v(Y_l)_{12}$.
Take a nonzero left kernel row on block $i$ and a nonzero right
kernel column on block $j$. Extend them by zero on the lower
and upper spaces, respectively, obtaining $\phi,\nu$. Then
\begin{equation}\label{eq:bridge-value}
 Q_D=\phi(uR_D-vS_D)\nu=\phi(B_iD+DB_j)\nu,\qquad B_l=vX_l+tuY_l.
\end{equation}
Some $k$-map gives $Q_D\ne0$ if either pair $\nu,B_j\nu$ or
$\phi,\phi B_i$ is linearly independent. Indeed in the first case prescribe $D\nu=0$,
$\phi DB_j\nu=1$ over the extension field, and in the second use
the transposed argument. By linearity some matrix unit then works.

\subsection{Odd-degree summands}
\begin{lemma}\label{thm:all-irreducible-odd-controlled}
Let $K=k(\alpha)$ be a field extension of odd degree $2m+1\ge3$. Multiplication by
$\alpha$ is represented by multipliers $x,y$ admitting a frame.
Neither multiplier has an eigenvalue in $k$.
\end{lemma}
\begin{proof}
Choose $\eta\in k^\times$ such that $\alpha/\eta=r^2$ in $K$,
since a nonsquare in $k$ remains nonsquare in odd degree.
Then $k[r]=K$. Write $M$ for the minimal polynomial of $r$ and
$q=b/a$. For $h=\pm1$ set
\[
 R=r+h,\quad D=1+qR^2,\quad
 u=\frac{r(1-qR^2)}D,\quad v=\frac{rR}D,\quad \gamma=qh-h^{-1}.
\]
The degree of $r$ makes $D$ a unit. We have
$u^2+4qv^2=r^2$ by $(1-qR^2)^2+4qR^2=D^2$.
Put $c=h+(qh)^{-1}$ and
\[
 W=v-q^{-1}=-h(r+c)/D,\qquad Z=r^2W .
\]
Since $u=(q/h)Z-\gamma v$, the pairs $(u,v)$ and $(Z,W)$
differ by an invertible affine transformation.

For one sign of $h$ the monomials in $Z,W$ of degrees $m,m-1$
form a basis. Indeed, $W\ne0$, and multiplying both lists by
$DW^{1-m}$ gives, up to nonzero factors in $k$, the evaluations
at $r$ of
\[
 (T+c)T^{2j}\quad(0\le j\le m),\qquad
 (T^2+2hT+hc)T^{2j}\quad(0\le j<m).
\]
Their degrees are $1,\ldots,2m+1$ in some order. If evaluation
gives a dependence, a nonzero combination must be a scalar multiple
of $M$. Put $z_0=hc=1+q^{-1}$. Modulo $T^2-z_0$ every displayed
polynomial lies in the line $k\cdot(T+c)$, since the second
parenthesis reduces to $2h(T+c)$. Failure for both signs would
put the remainder of $M$ in both $k\cdot(T+z_0)$ and
$k\cdot(T-z_0)$. If $z_0\ne0$, their intersection is zero and
$T^2-z_0\mid M$. If $z_0=0$, then $T\mid M$. Both contradict
irreducibility and $\deg M\ge3$.

Choose $ax_0^2+by_0^2=\eta$. Set $x=x_0u-2qy_0v$ and $y=y_0u+2x_0v$.
Then $ax^2+by^2=\eta(u^2+4qv^2)=\alpha$. The substitution has
determinant $2\eta/a\ne0$, so $x,y$ are an invertible affine
transform of $Z,W$. Subtract their constant terms to obtain
$\widetilde x,\widetilde y$. An invertible linear change preserves
the span of the monomials of each degree. Order the two lists
in $\widetilde x,\widetilde y$ by increasing second exponent,
with degree $m$ above degree $m-1$. The two multipliers send
lower vector $i$ to upper vectors $i,i+1$, respectively.
Restoring the constants leaves these corners unchanged.

Let $X,Y$ be multiplication by $x,y$ in this basis. Their corners
$E,F$ imply that $1,x,y$ are linearly independent over $k$.
Thus $x-\lambda$ and $y-\lambda$ are units in $K$ for every
$\lambda\in k$.
\end{proof}

A summand of order $2r+1$ is
called positive or negative according as its block sizes are
$(r+1,r)$ or $(r,r+1)$. The pencil $uE_r-vF_r$ is injective at
every geometric point by its extreme minors $u^r,(-v)^r$.
Its left kernel is spanned by $p_r=(v^{r-i}u^i)_{0\le i\le r}$,
also for $r=0$ with empty corners.

\begin{lemma}\label{lem:positive-negative-bridge}
Take a positive field block of degree $2r+1\ge3$ with corners
$E_r,F_r$ and a negative block of degree $2h+1$ with corners
$E_h^{\mathsf T},F_h^{\mathsf T}$, allowing $h=0$. Use $p_r$
and $p_h^{\mathsf T}$ in \eqref{eq:bridge-value}. The forms $Q_D$
have no common zero on $\mathbb P^1(\bar k)$ and include all
multiples of $q=v^2+tu^2$ by homogeneous forms of degree $r+h-1$.
\end{lemma}
\begin{proof}
In \eqref{eq:field-mixed-pair} take $D$ zero outside its lower-right block $M$. Then
\[
 Q_D=p_r(vE_r+tuF_r)M p_h^{\mathsf T}
      =q\,p_{r-1}M p_h^{\mathsf T}.
\]
The products of entries include every monomial of degree $r+h-1$.
It remains to consider $q=0$. At $[1:\zeta]$ with $\zeta^2=-t$
the extension $L=k(\zeta)$ has degree at most two. For the positive
field $K$, $K\otimes_k L$ remains a field since an irreducible
quadratic cannot acquire a root in an odd-degree extension. Also
$1,x_i,y_i$ are independent over $k$ by the corners $0,E_r,F_r$,
hence over $L$ after extension. Thus $\zeta x_i+ty_i$ lies outside
$L$, and its multiplication $B_i$ has no eigenvalue in $L$.
The independence of $\phi,\phi B_i$ now gives the claim
by \eqref{eq:bridge-value}.
\end{proof}

\begin{lemma}\label{thm:odd-field-chain-preparation}
Let $C$ be a direct sum of $2\ell+1$ odd-degree simple summands with
$\ell\ge1$ and at most one line. There are block upper triangular
sources $X,Y$ of norm $C$ with the field pairs of
Lemma~\ref{lem:mixed-field-norm-surjective} on the diagonal.
Their corner pencil has full column rank at every geometric point,
and $W+XW$ is not $X$-invariant for the lower space $W$.
Any zero pair has a nonzero incident block.
\end{lemma}
\begin{proof}
Choose $\ell+1$ nonlinear positives of degrees $2r_i+1$
($0\le i\le\ell$), possible since $2\ell\ge\ell+1$. Let the
negatives have degrees $2h_j+1$ ($1\le j\le\ell$). On each
nonlinear field take multipliers from
Lemma~\ref{thm:all-irreducible-odd-controlled}, identical for
equal factors. On nonlinear negatives transpose and interchange
the two spaces to give $E_{h_j}^{\mathsf T},F_{h_j}^{\mathsf T}$. Put the
possible scalar line $[\lambda]$ in the lower space with
$ax_0^2+by_0^2=\lambda$
if $\lambda\ne0$, taking the zero pair otherwise.

Order positives first. Map each negative $j$ into positives $j-1,j$
using \eqref{eq:field-mixed-pair}. All products of two off-diagonal
blocks vanish, preserving the norm. Put $q=v^2+tu^2$ and
$\Sigma=\{[u:v]\in\mathbb P^1(\bar k):uq=0\}$. For the link to
$j-1$ take $P_j=q u^{r_{j-1}+h_j-1}$ as the form in
Lemma~\ref{lem:positive-negative-bridge}. For the link to $j$ take
$Q_j$ nonzero throughout $\Sigma$. Indeed vanishing at each point
defines a proper $k$-subspace of the maps $D$ by that lemma.
In dimension $d$ their union has at most
$1+3(p^{d-1}-1)<p^d$ elements since the subspaces share zero.

The upper and lower dimensions differ by one. At any geometric
point a kernel vector of the combined pencil has negative components
$c_jp_{h_j}^{\mathsf T}$. Applying $p_{r_i}$ to each positive
equation gives $\sum_j c_j(P_je_{j-1}+Q_je_j)=0$ in coordinates
indexed from zero. Off $\Sigma$ all $P_j$ are nonzero, so reading
from the top forces every $c_j=0$. On $\Sigma$ read from the bottom
using the $Q_j$. Injectivity on the positives then gives the zero
vector. In particular the corner of $X$ is injective, so $W+XW$
is a hyperplane. If it were $X$-invariant, its annihilator would be a left
eigenline over $k$. Such a row vanishes on each positive block
since $X$ restricts there to a map with no eigenvalue in $k$. It then vanishes on every
nonlinear negative block by the diagonal action on the quotient.
The possible scalar line lies in $W$, so the row vanishes everywhere.
A zero pair has a nonzero incident block since $P_j\ne0$.
\end{proof}

\subsection{Even-degree summands and the semisimple case}
A simple summand of degree $2d\ge4$ contributes a square pencil.
We choose its sources so that the determinant of this pencil is
irreducible and append one block at a time, even for repeated factors.

\begin{lemma}\label{lem:even-field-source-choice}
Let $E=\F_{p^{2d}}$, $L=\F_{p^d}$ with $d\ge2$. For each
$\alpha\in E\setminus L$ one can solve $ax^2+by^2=\alpha$ with
$x\notin L$, $y=\kappa x+z$ and $z\in L$ for any generator
$\kappa$ of $L$ over $k$ with $U=\kappa^2+t^{-1}\ne0$.
\end{lemma}
\begin{proof}
Put $q=p^d\ge9$. Proper subfields contain at most
$\sum_{j=1}^{d-1}p^j\le(q-p)/2$ elements in total, and $U=0$
excludes at most two, so such $\kappa$ exist. Put $\nu=\alpha/a$.
Set $m=(q-1)/2>2$ and $F(T)=N_{E/L}(\nu-T)=T^2-\tau T+\delta$.
This polynomial has no root in $L$, and $\nu-c$ is square in $E$
exactly when $F(c)$ is square in $L$, since $F(c)^m=(\nu-c)^{(q^2-1)/2}$.
There are $m$ such $c$: factoring
$v^2-(c-\tau/2)^2=\delta-\tau^2/4\ne0$ gives $q-1$ pairs $(c,v)$,
two for each $c$. If none makes $Uc$ a square (zero allowed), they
are exactly the $m$ elements with $(Uc)^m=-1$. Then
\[
 F(T)^m=T^{2m}-(UT)^m-1
\]
since both sides agree on $L$, including zero, and have degree $q-1$.
Comparing terms of degrees $2m-1,2m-2$ gives successively
$\tau=0$ and $\delta=0$ since $p\nmid m$, a contradiction.
Take $z^2=Uc$ in $L$. As $tU\in L^\times$ is square in $E$,
we can solve $x^2+t(\kappa x+z)^2=tU(x+\kappa z/U)^2+c=\nu$.
Necessarily $x\notin L$.
\end{proof}

Both $x,y$ lie outside $L$ since $\kappa\ne0$, so neither has a
scalar eigenvalue. Writing $x^2=\tau x-\delta$ over $L$, in
$E=xL\oplus L$ the multiplication matrices are
\[
 X=\begin{pmatrix}K_\tau&I_d\\-K_\delta&0\end{pmatrix},\qquad
 Y=\diag(K_\kappa,K_\kappa)X+\diag(K_z,K_z),
\]
where $K_c$ is multiplication by $c$ on $L$. Thus
$h(u,v)=\det(uI_d-vK_\kappa)$ is the homogenized minimal polynomial
of $\kappa$. Its roots $[\gamma:1]$ are simple and conjugate,
with one-dimensional kernel and cokernel for the pencil.

\begin{lemma}\label{lem:closed-square-bridge}
Let the old sources be block upper triangular with field pairs
as in Lemma~\ref{lem:mixed-field-norm-surjective}, block diagonal norm
and an $(m+1)\times m$ corner pencil injective at every geometric
point. Let $f\in k[T]$ be monic irreducible of degree $2d\ge4$.
Fix the block constructed above for $\alpha=T\bmod f$ with
multipliers $x,y$ chosen as in Lemma~\ref{lem:even-field-source-choice}.
Assume that every old block corresponding to $f$ uses this same
pair of multipliers. Then one may append the new block while
preserving the stated properties of the old sources.
If $W+XW$ was not $X$-invariant for the old lower space $W$,
this persists. For an initial upper line one may achieve this
noninvariance already at the first extension.
\end{lemma}
\begin{proof}
Call the new block $j$. At a root $[\gamma:1]$ of $h$, take a nonzero left kernel
row $\phi$ of the old pencil and a right kernel vector $w\ne0$
of the new one over $k(\gamma)$. Let $i$ be the first index with
$\phi_i\ne0$. Then $\phi_i$ annihilates the $i$th diagonal pencil
by triangularity. For $\nu=\binom0w$, the upper part of $B_j\nu$
in \eqref{eq:bridge-value} is $(1+t\gamma^2)w\ne0$ since
$K_\kappa w=\gamma w$. Thus we can choose the new column pair
$(R_i,S_i)$ from \eqref{eq:field-mixed-pair} with
$\phi_i(\gamma R_i-S_i)_{12}w\ne0$.

Set $(R_l,S_l)=0$ for $i<l<j$. For $l<i$ solve backwards by
Lemma~\ref{lem:mixed-field-norm-surjective}
\[
 \mathcal L_{lj}(R_l,S_l)
 =-\sum_{l<r<j}\bigl(aX_{lr}R_r+bY_{lr}S_r\bigr).
\]
This keeps the norm block diagonal and does not change the test
by $\phi$ since $\phi_l=0$ for $l<i$. A kernel vector of the
enlarged pencil projects at this root to $cw$ on the new block.
Applying $\phi$ to the old equations forces $c=0$, so the old
injectivity suffices. Frobenius covers all other roots of $h$,
and away from them the new pencil is invertible.

The enlarged $W+XW$ meets the old space in the original $W+XW$.
Indeed if $u+Xv$ lies in the old space with $u,v\in W$, the new
corner $I_d$ forces the new part of $v$ and then of $u$ to vanish.
Thus noninvariance persists. For an initial scalar pair $x_0,y_0$ the row
$R_i=tD(Y_j+y_0I)=(R_H,R_W)$ ranges freely since $y\notin k$.
Now $W+XW$ has annihilator spanned by $\psi=(1,-R_W,0)$, as
$X(0,0,w')=(R_Ww',w',0)$. Invariance means $\psi X=x_0\psi$,
or $R_H+x_0R_W-R_WK_\tau=0$. This and vanishing of the pencil
test are two proper linear conditions on $D$ that can be avoided
simultaneously, since two proper subspaces cannot cover a vector space.
\end{proof}

\begin{proposition}\label{semi}
A semisimple matrix over $k$ of odd order at least three with
no quadratic summand and at most one linear summand has a regular
prepared pair with $Y+yI$ invertible for some $y\in k^\times$.
\end{proposition}
\begin{proof}
First use only the summands of odd degree. Their number is odd.
For three or more use Lemma~\ref{thm:odd-field-chain-preparation}.
For one nonlinear summand use Lemma~\ref{thm:all-irreducible-odd-controlled}.
Its pencil $uE_m-vF_m$ has full column rank and $X$ has no invariant
hyperplane since it has no eigenvalue in $k$. For a lone line take
a scalar pair on the upper space, using $(0,0)$ for the zero line.

For each distinct irreducible factor of even degree at least four,
choose one pair of multipliers by Lemma~\ref{lem:even-field-source-choice}
and use it for every occurrence of that factor. Append the corresponding
blocks one at a time by Lemma~\ref{lem:closed-square-bridge}. At least one such block is
present if we started with a lone line. Thus the corner pencil
has full column rank everywhere and $W+XW$ is not invariant.
Lemma~\ref{lem:constant-rank-pencil-frame} gives a frame with
the same lower space $W$, hence $\rho(X)\ne0$ by \eqref{eq:hyperplane}.
Any zero pair has a nonzero incident block from the odd construction
or the first even link. Thus Lemma~\ref{lem:mixed-field-norm-surjective}
gives regularity. Only the possible line contributes an eigenvalue
of $Y$ in $k$, so some nonzero translate is invertible.
\end{proof}

\subsection{Recovering the primary blocks}
We now join two blocks of type $f^s$, either alone or with a
simple summand of $S(A)$.

\begin{lemma}\label{lem:even-primary-coupling}
Let $f\in k[T]$ be monic irreducible and put $d=\deg(f^s)\ge2$
for $s\ge1$. Put $K=J_d$. One can choose $D$ similar to $C_{f^s}$ so that
for every $h\in k^\times$ the matrices
\[
 B=\begin{pmatrix}D&hK\\0&D\end{pmatrix},\qquad
 B^+=\begin{pmatrix}C_f&H&0\\0&D&hK\\0&0&D\end{pmatrix},
 \qquad H=e_1e_1^{\mathsf T}\in M_{\deg f,d}(k)
\]
are cyclic of types $f^{2s}$ and $f^{2s+1}$, respectively.
\end{lemma}
\begin{proof}
Fix a root $\lambda$ of $f$ in $\bar k$. Each elementary divisor
$f^j$ contributes exactly one eigenline at $\lambda$, generated by
$f^j/(T-\lambda)$ in $\bar k[T]/(f^j)$. Since the characteristic
polynomials are powers of $f$, it suffices to obtain nullity one.

For $C_{f^s}$ a nonzero left eigenvector has nonzero first entry
since $e_1$ is cyclic, and a right eigenvector has nonzero last entry
by back substitution. Move the last basis vector to the front, and
write $D,u,v$ for the operator, left row and right column in these
coordinates. Now $u_2v_1\ne0$. Negating the first basis vector
changes only the first term $u_2v_1$ in
$uKv=\sum_{i=1}^{d-1}u_{i+1}v_i$, reversing its sign.
Since $p$ is odd, one choice gives $uKv\ne0$ with $v_1\ne0$.

An eigenvector $(w,cv)$ of $B$ satisfies $(D-\lambda I)w=-chKv$,
so applying $u$ gives $c=0$. Thus the eigenline is spanned by
$(v,0)$. For $B^+$ the same argument gives
$(C_f-\lambda I)w'=-c'Hv$ for a vector $(w',c'v,0)$.
Since $Hv=v_1e_1$ pairs nontrivially with a left eigenvector
of $C_f$, again $c'=0$. This proves both claims.
\end{proof}

Fix $y\in k^\times$ for the next two lemmas.
\begin{lemma}\label{lem:translated-tail}
Consider the sources
\[
 \widehat X=\begin{pmatrix}X&R\\0&P\end{pmatrix},\qquad
 \widehat Y=\begin{pmatrix}Y&S\\0&Q\end{pmatrix},\qquad Q=yI+N,
\]
where $N$ is nilpotent and $L=Y+yI$ is invertible. Then
$\widehat Y+yI$ is invertible. The enlarged pair is regular if $(X,Y)$ is regular. If $X=Y=[0]$, it is regular exactly when
$R-SQ^{-1}P\ne0$.
\end{lemma}
\begin{proof}
The translate has invertible diagonal blocks $L,2yI+N$.
For a common anticommutant
$\left(\begin{smallmatrix}C&U\\V&H\end{smallmatrix}\right)$,
iteration of $V=-NVL^{-1}$ gives $V=0$, then
$H=-NH(2yI+N)^{-1}$ gives $H=0$. Thus $C$ anticommutes with
$X,Y$. For a regular core $C=0$ and $U=-L^{-1}UN=0$ by iteration.
For the zero scalar core $C=[c]$ the remaining equations are
$U=-cSQ^{-1}$ and $c(R-SQ^{-1}P)=0$, proving the criterion.
\end{proof}

\begin{lemma}\label{lem:prescribed-mixed-bridge}
Suppose $X,Y$ of norm $C$ have a frame
$(e_1,\ldots,e_{r+1};w_1,\ldots,w_r)$, allowing $r=0$, and
$L=Y+yI$ is invertible. For $d\ge2$ put
$B=\left(\begin{smallmatrix}D&2byJ_d\\0&D\end{smallmatrix}\right)$
with $D\in M_d(k)$ arbitrary. For $d=1$ take any plane $B$ in the
basis specified below. For every $H\in M_{2r+1,d}(k)$ there are
sources with norm
$\left(\begin{smallmatrix}C&(H,0)\\0&B\end{smallmatrix}\right)$.
A fixed frame gives corners $E_{r+d},F_{r+d}$ and retains the old
row entries. The new row is nonzero if $r=0$. Regularity and
invertibility of the translate by $y$ persist.
\end{lemma}
\begin{proof}
Put $K=J_d$, $\ell=e_d^t$ and take
\begin{equation}\label{eq:mixed-sources}
 \widehat X=\begin{pmatrix}X&R&0\\0&xI&I\\0&T&x'I\end{pmatrix},
 \qquad
 \widehat Y=\begin{pmatrix}Y&S&e_1\ell\\0&yI&K\\0&\xi I&yI\end{pmatrix}.
\end{equation}
For $d\ge2$ take $x=1$, $x'=-1$, $\xi=0$ and
$T=a^{-1}D-(1+ty^2)I$. The lower squares then have diagonal
blocks $I+T,y^2I$ and upper-right blocks $0,2yK$, respectively.

For $d=1$ write $B=\left(\begin{smallmatrix}c&s\\z&c\end{smallmatrix}\right)$,
$c=\tr B/2$. Take $s=z=0$ for a scalar. Otherwise use
$((B-cI)v,v)$ with $v$ cyclic, giving $s=1$ and both diagonal
entries $c$ by the trace. Since $K=0$, taking $x'=x$ gives lower
norm with diagonal $a(x^2+T)+by^2$ and off-diagonal entries
$2ax,2axT+2by\xi$. Hence take $x=x'=s/(2a)$,
$T=(c-by^2)/a-x^2$ and $\xi=(z-2axT)/(2by)$.
In either case the second lower source differs from $yI$ by a
square-zero matrix, so Lemma~\ref{lem:translated-tail} applies.
The mixed blocks of the norm are
$a(X+xI)R+b(LS+\xi e_1\ell)$ and $aR+b(Le_1\ell+SK)$.
Equating them to $H,0$ gives
\[
 LS-(X+xI)SK=(X+xI)Le_1\ell+b^{-1}H-\xi e_1\ell,\quad
 R=-t(Le_1\ell+SK).
\]
Solve for the columns of $S$ from last to first since $K$ is
strictly lower triangular and $L$ invertible.

For bases $(f_j),(g_j)$ of the two new summands use the frame
\[
 (f_1,\ldots,f_d,e_1,\ldots,e_{r+1};\,g_1,\ldots,g_d,w_1,\ldots,w_r).
\]
Modulo the lower space, $\widehat Xg_j=f_j$ and
$\widehat Yg_j=f_{j+1}$ with $f_{d+1}=e_1$. The row retains its
old entries and $R e_d=-tLe_1$ gives a nonzero entry for $r=0$.
\end{proof}

\begin{proposition}\label{nonzero}
Let $p$ be odd and $a,b$ units modulo $p^e$. Every matrix of odd
order $n\ge5$ with nonzero reduction modulo $p$ has a controlled
binary representation modulo $p^e$.
\end{proposition}
\begin{proof}
Write $A$ for the reduction. In $S(A)$ set aside the quadratic
summands and pairs of lines as planes. If one line must remain,
choose one coming from an exponent greater than one if possible,
then give preference to a nonzero line. The remaining sum $C$ has odd order. If its order exceeds one, Proposition~\ref{semi} and
Lemma~\ref{thm:odd-controlled-finite-lift} give a determinant
variation at some $y$. If $C=[\lambda]$, solve $ax_0^2+bz_0^2=\lambda$,
using $(0,0)$ for $\lambda=0$, and take $y\in k^\times$ with
$y\ne-z_0$. On this line the basis can be any unit over the dual
numbers. We verify the row and regularity at the first extension below.

\smallskip\noindent\emph{Extension of the target.}
Adjoin the planes, restore the odd powers $f^{2s+1}$ for $s\ge1$
and append the even powers $f^{2s}$, in any order for which the
summand being replaced is present. Each step has a fixed model
\[
 C'=\begin{pmatrix}C&(H_*,0)\\0&B\end{pmatrix}
\]
as in Lemma~\ref{lem:prescribed-mixed-bridge}, with $C$ now denoting
the current target. For direct adjunction take $H_*=0$.
For $f^{2s}$ or $f^{2s+1}$ put $d=\deg(f^s)$. If $d\ge2$, use
Lemma~\ref{lem:even-primary-coupling} with $h=2by$ for $B$ and,
in a replacement, map the first new coordinate to the first
companion vector of the chosen summand $C_f$ and all others to zero.
If $d=1$, then $f=T-\mu$ and
$B=\left(\begin{smallmatrix}\mu&1\\0&\mu\end{smallmatrix}\right)$.
In a replacement take $H_*$ with image the selected line, so
$C'-\mu I$ joins the two new vectors to that line in a chain of length three.

For the current basis $P$ use $H=P^{-1}H_*$ in
Lemma~\ref{lem:prescribed-mixed-bridge}. The formulas work over the
dual numbers since $P,L$ are invertible modulo $\epsilon$. Before
the fixed frame permutation the norm is
$\diag(P,I)^{-1}C'\diag(P,I)$. All model identifications and frame
permutations are independent of $P$, so the final determinant is
$c$ times the initial one for a fixed $c\in k^\times$. Prescribe
the latter as $(\delta/c)(1+\epsilon)$.

\smallskip\noindent\emph{Starting from a line.}
There is a first extension since $n>1$. It gives a nonzero row.
If $\lambda\ne0$, the scalar pair is regular by
\eqref{eq:trace-annihilator}. For a zero line restore its higher
odd power first if present. Otherwise all odd powers
of linear factors are single zero lines by our choice. Since $A\ne0$, there
is a quadratic summand or an even power. Adjoin one of these first.
Thus the first step gives either a single nilpotent Jordan block
or a direct sum with a cyclic $B$.

If regularity failed over $k$, Lemma~\ref{lem:translated-tail}
would give $(R,0)=zP_1$, $(S,\ell)=zQ_1$ for a row $z$ and the
two lower sources $P_1,Q_1$ in \eqref{eq:mixed-sources}.
The norm would be
$\left(\begin{smallmatrix}0&zB\\0&B\end{smallmatrix}\right)$,
similar to $[0]\oplus B$ by a shear. This excludes a single Jordan
block. For direct adjunction $zB=0$. If $B$ is invertible then
$z=0$. Otherwise $B$ is block upper triangular with equal
diagonal blocks (for $d=1$ it is nilpotent). A nonzero left null
row $v$ of the second block gives $(0,v)$ spanning the left
kernel of $B$ by cyclicity. Then the last $d$ entries
of $zP_1=(R,0)$ force $z=0$ since $x'=-1$ or $1/(2a)$.
This contradicts $zQ_1=(S,\ell)$.

All further steps preserve regularity, the nonzero row and
the invertible translate by Lemma~\ref{lem:prescribed-mixed-bridge}. The resulting determinant variation
for $A$ yields the claim by Lemma~\ref{thm:odd-controlled-finite-lift}.
\end{proof}

\section{Divisible targets and completion of the proof}\label{sec:zeros}

Let $R=\Z/p^e\Z$, $k=\F_p$ with $p$ odd and $e\ge1$.
After division by the first weight the form is $X^2+tY^2$,
$t\in R^\times$. To represent targets in $pM_n(R)$ we first
represent $\lambda I$, $\lambda\in pR$, in dimension
\begin{equation}\label{eq:bound}
 N=N_p=q(2q-1)=\binom{d+2}{2},\qquad q=p^{e-1},\quad d=2q-2.
\end{equation}

\subsection{A scalar representation and its frame}
On the free $R$-module $M=R[x,y]_{\le d}$ of rank $N$ let
$\theta f=f(ty,-x)$ and put $X_0=x\theta$, $Y_0=y\theta$, discarding
terms above degree $d$. Both operators raise degree, and
$X_0^2+tY_0^2=(x\theta(x)+ty\theta(y))\theta^2=0$.
Since $\theta$ is invertible on each homogeneous layer, the images
of that layer under $X_0,Y_0$ span the next. Thus words in the pair
applied to $1$ span $M$, also after reduction.

\begin{lemma}\label{quantum-scalar}
For every $\lambda\in pR$ there are $X,Y\in M_N(R)$ with
$X^2+tY^2=\lambda I_N$ and $(X,Y)\equiv(X_0,Y_0)\pmod p$.
\end{lemma}
\begin{proof}
For $e=1$ take the zero pair on a line. Suppose $e\ge2$.
Extend scalars from $R$ to $R[i]=R[T]/(T^2+t)$, with $i$ the
class of $T$. The involution $\iota$ sending $i$ to $-i$ has
fixed ring $R$, even when the polynomial splits. Set
$U_0=X_0+iY_0$, $V_0=X_0-iY_0$ over this ring. Then
$V_0U_0=-U_0V_0$. Since $\theta(x\pm iy)=\mp i(x\pm iy)$,
the $e_{ab}=U_0^aV_0^b1$, $a+b\le d$, are unit multiples of
$(x+iy)^a(x-iy)^b$ and form a basis because $2i$ is a unit.
In these coordinates $\iota e_{ab}=(-1)^{ab}e_{ba}$,
$U_0e_{ab}=e_{a+1,b}$ and $V_0e_{ab}=(-1)^a e_{a,b+1}$,
with terms beyond the cutoff set to zero.

Let $W_j$ be spanned by the vectors with $a-b=j$.
Then $\iota W_j=W_{-j}$, and $U_0,V_0$ shift $j$ by $1,-1$.
On $W_0$ use $g_l=(-1)^{l(l+1)/2}e_{ll}$ for $0\le l<q$.
Here $V_0U_0=J_q$ and $\iota g_l=(-1)^l g_l$.
Put $C=J_q+\lambda I$. For commuting matrices congruent modulo
$p^j$, $j\ge1$, the binomial theorem gives congruent $p$th
powers modulo $p^{j+1}$. Starting with $C\equiv J_q\pmod p$
and iterating $e-1$ times gives $C^q=J_q^q=0$ in $R$.
Consequently $Tg_l=C^lg_0$ defines an upper unitriangular
matrix $T\equiv I\bmod p$ satisfying $TJ_qT^{-1}=C$.

Set $U=U_0T^{-1}$ on $W_0$, $U=U_0$ on positive indices and
$V=TV_0$ on $W_1$. For odd $1\le j<d$, the map
$U_j=U_0|_{W_j}:W_j\to W_{j+1}$ is invertible. Indeed degrees
in $W_j$ stop at $d-1$, and the inverse sends $e_{ab}$ to
$e_{a-1,b}$. On $W_{j+1}$ put $V=V_0+2\lambda U_j^{-1}$.
Keep $V=V_0$ on odd indices $j>1$ and determine the remaining
restrictions by $V=\iota U\iota$.

On $W_0$ we have $VU+UV=C+\iota C\iota=2\lambda I$, since
$\iota J_q\iota=-J_q$. On $W_1$ the factors $T^{-1}T$ cancel
in $UV$. Each inverse term adds $2\lambda I$ to $VU$ on $W_j$
and to $UV$ on $W_{j+1}$. These pairs exhaust the positive
indices, and conjugation gives the identity on the negative ones.
Finally $X=(U+V)/2$ and $Y=(U-V)/(2i)$ descend to $R$, have
the prescribed reductions and satisfy $X^2+tY^2=(UV+VU)/2$.
\end{proof}

\begin{lemma}\label{thm:uniform-quantum-frame}
For $e\ge2$ the pair $\bar X_0,\bar Y_0$ has a frame with $\rho(\bar X_0)_1=-1$.
\end{lemma}
\begin{proof}
Write $X=\bar X_0$, $Y=\bar Y_0$, $N=2m+1$ and $q=2u+1$.
Split $M/pM=\mathcal E\oplus\mathcal O$ by even and
odd degree. For $0\le j\le 2u$ use the bases
\[
 e_{jc}=x^{2j-c}y^c\quad(0\le c\le2j),\qquad
 f_{jc}=\theta^{-1}(x^{2j-1-c}y^c)\quad(0\le c<2j).
\]
Then $(Xf_{jc},Yf_{jc})=(e_{jc},e_{j,c+1})$. We join these chains
at their endpoints $s_j=e_{j0}$, $h_j=e_{j,2j}$ in two steps.

For odd $1\le j<2u$ put $w_j=h_{j-1}-s_j$ and let $\mathcal K$
be their span. On $\mathcal O$ define $T$ with values in $\mathcal E$ by
\[
 Tx=h_{2u},\qquad TXs_j=h_j+\delta_{j1}h_{2u},\qquad
 TYs_j=s_{j+1}
 \qquad (1\le j<2u,\ j\ \text{odd}),
\]
and zero on the other monomials. The specified inputs are $x$,
$t^{2j}xy^{2j}$ and $t^{2j}y^{2j+1}$. Since $Xh_i=x^{2i+1}$ and
$Yh_i=x^{2i}y$ below the cutoff, $T$ kills both images of $h_i$ for $i>0$. It also
kills both images of $s_i$ for positive even $i$, by degree. Hence
$TXT=TYT=0$, $TXw_j=-h_j$ and $TYw_j=-s_{j+1}$, including $j=1$
where $Xh_0=x$.

Take $W=\{f+Tf:f\in\mathcal O\}\oplus\mathcal K$ as the lower
space. The $w_j$ are independent by their $s_j$ coordinates, so
$\dim W=q(q-1)+u=m$. Modulo $W$ the projection is
$\pi(e+f)=[e-Tf]\in\mathcal E/\mathcal K$ for $e\in\mathcal E$,
$f\in\mathcal O$. Thus
\[
 (\pi X,\pi Y)(f_{jc}+Tf_{jc})=([e_{jc}],[e_{j,c+1}]),\qquad
 (\pi X,\pi Y)w_j=([h_j],[s_{j+1}]).
\]
List the $e_{jc}$ lexicographically, omitting each odd-indexed $s_j$
as $[s_j]=[h_{j-1}]$. This gives the upper basis. The displayed
pairs run through its consecutive classes exactly once, the $w_j$
joining each odd chain to the next even one. Ordering the lower
basis accordingly gives $E_m,F_m$. The upper list begins at $1$
and ends at $h_{2u}$. Since $\pi X1=-[h_{2u}]$, the first entry
of $\rho(X)$ is $-1$.
\end{proof}

\subsection{Enlargement and lifting}
\begin{proposition}\label{high}
Let $N_p$ be as in \eqref{eq:bound}. For every odd $n>N_p$, each
$A\in pM_n(R)$ admits a controlled representation by $X^2+tY^2$.
\end{proposition}
\begin{proof}
Take $\lambda=A_{1,1}$ and represent $\lambda I_N$ by
Lemma~\ref{quantum-scalar}. For $e\ge2$ lift the basis of
Lemma~\ref{thm:uniform-quantum-frame} and correct both corners
one digit at a time by \eqref{eq:frame-tangent}. Conjugation
preserves the scalar target. For $e=1$ start with the zero pair
on a line and empty corners.

Adjoin planes up to order $n$ by Lemma~\ref{lem:prescribed-mixed-bridge}
with $a=y=1$, $b=t$, $B=\lambda I_2$ and $H=0$. Its formulas
over $R$ give $x=x'=\xi=0$, $T=\lambda-t$, $R_{\rm col}=-tLe_1$ and
$S_{\rm col}=L^{-1}XLe_1$ for the mixed columns.
Here $L=Y+I$ is initially invertible by
nilpotence modulo $p$ and the new translate has diagonal blocks
$L,2I_2$. The row retains its old entries and for $e=1$ acquires
$-t$ at the first step. If $A=\lambda I_n$, take $S=I_n$.
This includes every target under consideration when $e=1$.

\smallskip\noindent\textit{The residue spaces.}
Let $X_*,Y_*$ be the enlarged pair modulo $p$. On the initial
space $C$ of dimension $N$, $Y_*$ is nilpotent and on the quotient
it is unipotent. For large $s$ we have $\ker Y_*^s=C$ and
$k^n=C\oplus W$ with $W=\im Y_*^s$, since $W$ maps onto the
quotient of the same dimension. Put $\mathcal C=\mathcal C(X_*,Y_*)$. Each $Z\in\mathcal C$
preserves both spaces by anticommutation. As $Y_*$ is unipotent on
$W$, $(Y_*+I)^s ZW=(-1)^s Z(Y_*-I)^sW=0$. As $p$ is odd,
$Y_*+I$ is invertible on $W$, so $ZW=0$.
For the cyclic vector $w$ of $C$, the map $Z\mapsto Zw$ is thus
injective on $\mathcal C$, since $Z$ passes through each word in
$X_*,Y_*$ up to sign.

\smallskip\noindent\textit{Correcting the digits.}
For nonscalar $A$ write $A=\lambda I_n+p^rD$ with $1\le r<e$ maximal.
Then $\bar D\ne0$ and $\bar D_{1,1}=0$, so $\bar D$ is nonscalar.
Choose $0\ne z\in W$ since $n>N$, and $v$ with $v,\bar Dv$
independent since $\bar D$ does not preserve every line.
Send $(z,w)$ to $(v,\bar Dv)$ by a determinant-one basis change,
scaling a third column if necessary. Lift it to $S\in\SL_n(R)$
by Lemma~\ref{sl}. Put $D_0=S^{-1}DS$, so $\bar D_0z=w$.

Fix a lift of $z$. For a row $h$ over $R$ with $hz=0$ put
\[
 P_h=I+zh,\qquad B(h)=\lambda I+p^rP_h^{-1}D_0P_h .
\]
Then $\det P_h=1$ and $P_h^{-1}=I-zh$. Start at $j=r$ with $h=0$
and the scalar solution. Given $X^2+tY^2\equiv B(h)\pmod{p^j}$
for $r\le j<e$, put $E_j=(B(h)-X^2-tY^2)/p^j\bmod p$.
By injectivity prescribe $\ell(Zw)=-\tr(ZE_j)$ on $\mathcal Cw\subset C$,
extend to vanish on $W$, and lift with $\ell z=0$ by completing $z$
to a basis. Set $h'=h+p^{j-r}\ell$. Expanding the product gives
\[
 B(h')-B(h)=p^j(D_0z\ell+z\psi)
\]
with $\psi=-\ell D_0P_h-h'D_0z\ell$, by $P_{h'}^{-1}=P_h^{-1}-p^{j-r}z\ell$.
Even for $j=r$ the change in the error therefore pairs with
$Z\in\mathcal C$ to give $\ell(Zw)$ since $Zz=0$. The new error belongs to $\im dQ$
by \eqref{eq:trace-annihilator}. As the norm vanishes modulo $p$,
\eqref{eq:frame-tangent} gives a preimage with zero corners.
Add $p^j$ times a lift of this preimage with zero corners, correcting
the digit since $2j\ge j+1$. Replace $h$ by $h'$. The residue pair is unchanged,
so iteration gives the result with final basis $SP_h$.
\end{proof}

\Needspace{10\baselineskip}
\begin{proof}[Proof of Theorem~\ref{thm:main}]
Each of \ref{it:even} and \ref{it:large} implies \ref{it:some},
which implies \ref{base} by Proposition~\ref{gn:uniform}.
Assume \ref{base} and fix $a,b,c$ as in Proposition~\ref{cor:reduction}.
Every value of $Q_{a,b,c}$ is a value of $Q_{\ba}$ in the same order.

For $n=2$, \eqref{gn:C0} is Lee's ternary criterion
\cite[Corollary~2.2]{Lee2018}. For even $n\ge4$,
Proposition~\ref{thm:scalar-recovery} applies if $c$ is odd or the
target is scalar modulo two. Proposition~\ref{binary-only-integral-assembly}
covers the remaining case. This proves \ref{it:even}.

For each odd prime $p\mid abc$ take $e=v_p(abc)$ in
\eqref{eq:bound}. We may take
\[
 N(\ba)=1+\max\bigl(\{4\}\cup\{N_p:p\text{ odd},\ p^2\mid abc\}\bigr),
\]
since $N_p=1$ when $e=1$. By \ref{it:even} it remains to treat odd
$n\ge N(\ba)$. Fix $A\in M_n(\Z)$. At each odd $p\mid abc$ we have
$n>N_p$. Use the units $u,v$ from \eqref{eq:binary-weights}.
If $\bar A\ne0$, Proposition~\ref{nonzero} gives \eqref{eq:controlled}.
Otherwise apply Proposition~\ref{high} to $u^{-1}A$ with $t=v/u$
and multiply the equality by $u$. Thus the hypotheses of
Proposition~\ref{local-reduction} hold, vacuously if $abc$ has
no odd prime divisor. It follows that $Q_{a,b,c}$ represents $A$
over $\Z$. The bound is independent of $A$, proving \ref{it:large}.
\end{proof}

\section*{Use of generative AI}
A generative AI tool was used in a supporting role for editing the exposition, proofreading, LATEX preparation, and consistency checks of the arguments, calculations, and references. The authors take full responsibility for the content and correctness of this work.


\begin{thebibliography}{99}
\footnotesize
\setlength{\itemsep}{0pt}
\setlength{\parskip}{0pt}

\bibitem{AggarwalRam2022}
D.~Aggarwal and S.~Ram,
\newblock Polynomial matrices, splitting subspaces and Krylov subspaces over finite fields,
\newblock \emph{Finite Fields Appl.} \textbf{83} (2022), Paper No.~102081.

\bibitem{KnuppelNielsen2003}
F.~Kn\"uppel and K.~Nielsen,
\newblock $k$-fold anti-invariant subspaces of a linear mapping,
\newblock \emph{Linear Algebra Appl.} \textbf{375} (2003), 13--19.

\bibitem{KooLee2025}
B.~Koo and J.~Lee,
\newblock Integral matrices as diagonal quadratic forms II,
\newblock \emph{Linear Multilinear Algebra} \textbf{73} (2025), no.~11, 2660--2667.

\bibitem{Lee2018}
J.~Lee,
\newblock Integral matrices as diagonal quadratic forms,
\newblock \emph{Linear Multilinear Algebra} \textbf{66} (2018), no.~4, 742--747.

\bibitem{Vaserstein1986}
L.~N. Vaserstein,
\newblock Every integral matrix is the sum of three squares,
\newblock \emph{Linear Multilinear Algebra} \textbf{20} (1986), no.~1, 1--4.

\end{thebibliography}
\end{document}